\documentclass[11pt,reqno]{amsart}
\usepackage[margin=1in]{geometry}
\usepackage{amsmath,amssymb,amsthm}
\usepackage{bbm}
\usepackage{enumerate}
\usepackage[colorlinks=true,linkcolor=black,citecolor=black,urlcolor=black]{hyperref}
\makeatletter
\def\@settitle{\begin{center}\baselineskip14\p@\relax\bfseries\@title\end{center}}
\def\author@andify{%
  \nxandlist{\unskip,\penalty-1 \space\ignorespaces}%
    {\unskip\hspace{1.2em}\@@and\hspace{1.2em}}%
    {\unskip,\penalty-2 \space\@@and~}}
\def\@setauthors{%
  \begingroup
  \def\thanks{\protect\thanks@warning}%
  \trivlist
  \centering\footnotesize \@topsep30\p@\relax
  \advance\@topsep by -\baselineskip
  \item\relax
  \author@andify\authors
  \def\\{\protect\linebreak}%
  \authors
  \endtrivlist
  \endgroup}
\def\maketitle{\par
  \@topnum\z@
  \@setcopyright
  \thispagestyle{firstpage}%
  \ifx\@empty\shortauthors \let\shortauthors\shorttitle
  \else \andify\shortauthors
  \fi
  \@maketitle@hook
  \begingroup
  \@maketitle
  \toks@\@xp{\shortauthors}\@temptokena\@xp{\shorttitle}%
  \toks4{\def\\{ \ignorespaces}}%
  \edef\@tempa{\@nx\markboth{\the\toks4 \the\toks@}{\the\@temptokena}}%
  \@tempa
  \endgroup
  \c@footnote\z@
  \@cleartopmattertags}
\def\section{\@startsection{section}{1}%
  \z@{.7\linespacing\@plus\linespacing}{.5\linespacing}%
  {\normalfont\bfseries\centering}}
\makeatother

\allowdisplaybreaks
\numberwithin{equation}{section}
\newtheorem{theorem}{Theorem}[section]
\newtheorem{lemma}[theorem]{Lemma}
\newtheorem{corollary}[theorem]{Corollary}
\theoremstyle{definition}
\newtheorem{definition}[theorem]{Definition}
\newtheorem{hypothesis}[theorem]{Hypothesis}
\theoremstyle{remark}
\newtheorem{remark}[theorem]{Remark}

\newcommand{\PP}{\mathbb P}
\newcommand{\EE}{\mathbb E}
\newcommand{\R}{\mathbb R}
\newcommand{\LL}{\mathbb L}
\newcommand{\1}{{\mathbbm 1}}
\newcommand{\sF}{\mathcal F}
\newcommand{\sG}{\mathcal G}
\newcommand{\sC}{\mathcal C}
\newcommand{\sM}{\mathcal M}
\newcommand{\sN}{\mathcal N}
\newcommand{\cP}{\mathcal P}
\newcommand{\cW}{\mathcal W}
\newcommand{\wt}{\widetilde}
\newcommand{\la}{\lambda}
\newcommand{\ga}{\gamma}
\newcommand{\ka}{\kappa}
\newcommand{\al}{\alpha}
\newcommand{\de}{\delta}
\newcommand{\si}{\sigma}
\newcommand{\sperp}{\scriptscriptstyle\perp}
\newcommand{\bzero}{\mathbf 0}
\newcommand{\dL}{\,dL_{(t-a)^+}}
\newcommand{\dLs}{\,dL_{(s-a)^+}}
\newcommand{\dB}{\,dB_{L_{(t-a)^+}}}
\newcommand{\dBs}{\,dB_{L_{(s-a)^+}}}
\newcommand{\Rz}{\1_{\{R^a_t=0\}}}

\begin{document}

\title[Mean-Field FBSDEs Driven by Sub-Diffusions]{Mean-Field Forward-Backward Stochastic Differential Equations Driven by Sub-Diffusions}

\author{Shuaiqi Zhang}
\address{School of Mathematics, China University of Mining and Technology, Xuzhou, Jiangsu 221116, China}
\email{shuaiqiz@hotmail.com}
\thanks{The research of S. Zhang is supported by the Humanities and Social Sciences Foundation of the Ministry of Education of China (Application of Anomalous Sub-diffusion in Insurance and Finance, Grant No.\ 24YJA910008) and by the National Natural Science Foundation of China (Grant No.\ 12571519). The research of Z.-Q. Chen is partially supported by a Simons Foundation fund.}

\author{Zhen-Qing Chen}
\address{Department of Mathematics, University of Washington, Seattle, WA 98195, USA}
\email{zqchen@uw.edu}

\begin{abstract}
We establish the existence and uniqueness of solutions to fully coupled mean-field forward-backward stochastic differential equations (MF-FBSDEs) driven by the anomalous sub-diffusion $B_{L_{(t-a)^+}}$, where $a\ge0$ is the initial wake-up time of the sub-diffusion. Here $B$ is a $d$-dimensional Brownian motion and $L_t:=\inf\{r>0: S_r>t\}$, $t\ge 0$, is the inverse of a subordinator $S$ with positive drift $\ka>0$ that is independent of $B$. The coefficients are random, and all of them, including $b$ and $g$, may depend on $Z$ and on the joint law of $(X,Y,Z)$. The forward and the backward components may have different dimensions, which are related through a matrix $G$ of full rank. The equation involves the two clocks $dt$ and $dL_{(t-a)^+}$. The existence and uniqueness of the solution are obtained under a single monotonicity condition, in which the coefficients of the second clock are weighted by its density with respect to $dt$. The condition may be degenerate in $X$ or in $(Y,Z)$. The martingale representation theorem for sub-diffusions plays an important role in the proof. We also prove that the solution depends continuously on the initial datum and on the terminal function. In the particular case $S_t=t$ and $a=0$, our results cover and extend a result of Bensoussan, Yam and Zhang (Stochastic Process.\ Appl., 2015) for MF-FBSDEs driven by Brownian motion. Fully coupled MF-FBSDEs with these two clocks arise, for example, in pricing, hedging and control problems for financial markets with periods of low trading activity. In such a market, $dt$ is the physical clock and $dL_{(t-a)^+}$ is the market clock.
\end{abstract}

\date{December 28, 2026}
\maketitle



\section{Introduction}\label{S1}

Mean-field models describe the collective behavior of systems with a large number of interacting particles or agents. Their probabilistic origins lie in kinetic theory and in McKean--Vlasov dynamics. In the kinetic model of Kac \cite{Kac1956} and in the nonlinear Markov processes of McKean \cite{McKean1966}, the evolution of a representative particle depends on the distribution of the population. Distribution dependent stochastic systems now play an important role in stochastic control, interacting particle systems, mathematical finance, statistical physics and game theory.

The theory of mean field games of Lasry and Lions \cite{LasryLions2006, LasryLions2007} stimulated the study of distribution dependent stochastic systems. In parallel, mean-field stochastic control of systems driven by Brownian motion led to controlled McKean--Vlasov equations and to mean-field forward-backward stochastic differential equations (MF-FBSDEs), which arise as optimality systems; see, for example, \cite{Yong2013, CarmonaDelarue2013, BensoussanYamZhang2015}. Forward-backward stochastic differential equations (FBSDEs) are a basic tool in stochastic control and in the theory of nonlinear partial differential equations. An FBSDE is called fully coupled if the coefficients of the forward equation depend on the solution of the backward equation. In the Brownian setting, the well-posedness of fully coupled FBSDEs on an arbitrary finite time horizon is proved under monotonicity conditions by the method of continuation; see Hu and Peng \cite{HuPeng1995}, Yong \cite{Yong1997} and Peng and Wu \cite{PengWu1999}. When the coefficients also depend on the law of the solution, an additional nonlinearity appears. Buckdahn, Djehiche, Li and Peng \cite{BuckdahnEtAl2009} introduced mean-field backward stochastic differential equations (BSDEs) driven by Brownian motion by a limit procedure. Buckdahn, Li and Peng \cite{BuckdahnLiPeng2009} connected these equations with nonlocal partial differential equations. Carmona and Delarue \cite{CarmonaDelarue2013} proved an existence result for fully coupled mean-field FBSDEs driven by Brownian motion. Bensoussan, Yam and Zhang \cite{BensoussanYamZhang2015} established existence, uniqueness and stability for MF-FBSDEs driven by Brownian motion under monotonicity conditions. All the works cited in this paragraph concern systems driven by Brownian motion. They form the Brownian theory on which the present paper builds.

Most of the mean-field literature is concerned with systems driven by Brownian motion, or by other processes that evolve on the ordinary clock. However, in many environments the observed dynamics is slower than Brownian diffusion, because particles, agents or economic activities experience random trapping or waiting periods. Such phenomena are more appropriately modeled by anomalous sub-diffusions. Anomalous sub-diffusions are Brownian motions time-changed by the inverse of a non-deterministic subordinator; see Metzler and Klafter \cite{MetzlerKlafter2000} and Meerschaert and Scheffler \cite{MeerschaertScheffler2004}. A Brownian motion time-changed in this way has numerous inactive periods, and it is not a Markov process.

We describe the details. A L\'evy process is a process with stationary independent increments and right continuous paths with left limits that starts at $0$. A subordinator is a real-valued L\'evy process with nondecreasing paths. Every subordinator $S=\{S_t;\, t\ge0\}$ has the form $S_t=\ka t+S^0_t$, where $\ka\ge0$ is a constant, called the drift, and $S^0$ is a pure jump subordinator. The jumps of $S^0$ of size in a Borel set $A\subset(0,\infty)$ occur at the rate $\nu(A)$, where $\nu$ is the L\'evy measure of $S$ on $(0,\infty)$ with $\int_0^\infty(1\wedge x)\,\nu(dx)<\infty$. In this paper the drift is positive, $\ka>0$. Remark \ref{R:kappa0} explains what fails in the driftless case $\ka=0$. The inverse subordinator $L=\{L_t;\, t\ge0\}$ is defined by
\begin{equation}\label{e:1.1}
L_t:=\inf\{r>0:\ S_r>t\}\quad\text{for } t\ge0.
\end{equation}
Since $\ka>0$, the process $S$ is strictly increasing, so $L$ is continuous and nondecreasing in $t$. If $S$ jumps at time $r$ from $S_{r-}$ to $S_r$, then $L$ stays constant on the time interval $[S_{r-},S_r]$. We call such an interval a flat period of $L$. When $\nu$ is nontrivial, there are infinitely many flat periods. We refer to $t$ as physical time and to $L_t$ as operational time.
 Let $B$ be a $d$-dimensional Brownian motion independent of $S$. The time-changed process $\{B_{L_t};\, t\ge0\}$ is a typical example of a sub-diffusion. Its mean square displacement is $\EE[|B_{L_t}|^2]=d\,\EE[L_t]$. If $\int_{(0,\infty)}x\,\nu(dx)=\infty$, then $\lim_{t\to\infty}t^{-1}\,\EE[L_t]=0$, so the displacement grows slower than linearly in $t$ and the process is anomalous. Each component of $B_{L_t}$ is a continuous martingale whose quadratic variation process is $L_t$. If $\nu\ne0$, then $B_{L_t}$ is not a Markov process. It stays constant on the flat periods of $L$. For every $\varepsilon>0$, the jumps of $S$ of size larger than $\varepsilon$ occur according to a Poisson process with rate $\nu((\varepsilon,\infty))$. When $\nu$ is an infinite measure, $L$ has infinitely many short flat periods in every time interval $[0,t]$ with $t>0$, but only finitely many flat periods longer than $\varepsilon$. The sub-diffusion $B_{L_t}$ therefore matches the observation that a financial market has small corrections all the time, but long bear markets occur only rarely.

The stochastic analysis and control theory of sub-diffusions driven by inverse subordinators have been developed in a series of works by the authors. All the results cited in this paragraph concern systems driven by sub-diffusions, without dependence on laws. Necessary and sufficient stochastic maximum principles for controlled sub-diffusions are derived in \cite{ZhangChenSMP2024}, together with an existence and uniqueness theory for BSDEs driven by sub-diffusions \cite[Section 4]{ZhangChenSMP2024}. The martingale representation theorem for sub-diffusions, on which this BSDE theory is based, is established in \cite{ZhangChenMRT2026}. It holds with respect to a filtration $\{\wt\sF^a_t\}_{t\in[0,T]}$, where $0\le a<T$, which is recalled in Section \ref{S2}. This theorem plays an important role in the present paper; see item (iv) below. The filtration $\{\wt\sF^a_t\}$ contains the information generated by $B$ up to the random time $L_{(t-a)^+}$ and by the path of $L$ on $[0,T-a]$.
The stochastic maximum principle and the BSDE theory are extended to multi-dimensional systems and to general subordinators that are not compound Poisson processes in \cite{ZhangChenGeneralSMP2026}. We work with the filtration $\{\wt\sF^a_t\}_{t\in[0,T]}$ throughout this paper. Fully coupled FBSDEs driven by sub-diffusions are studied in \cite{ZhangChenFBSDE2024}, where existence and uniqueness on an arbitrary finite horizon are proved under Lipschitz and monotonicity conditions. A stochastic maximum principle for fully coupled FBSDEs driven by sub-diffusions is obtained in \cite{ZhangChenCoupledSMP2024}. The results of \cite{ZhangChenFBSDE2024,ZhangChenCoupledSMP2024} show that monotonicity conditions and the method of continuation can be used for systems driven by sub-diffusions, provided that the contributions of the ordinary clock and of the operational clock are treated separately.

There is increasing interest in the mean-field theory of stochastic systems that are driven by processes other than Brownian motion. Coupled mean-field FBSDEs driven by fractional Brownian motion are studied in \cite{SinRiKim2022}. Fractional Brownian motion introduces memory through its covariance structure. In contrast, the anomalous sub-diffusion $B_{L_t}$ is generated by a random operational clock, and it stays constant on the random time intervals on which $L$ is constant. Camilli and De Maio \cite{CamilliDeMaio2019} study a mean field game in which the state process of an agent satisfies $dX_t=b\,dL_t+\si\,dB_{L_t}$, where $L$ is the inverse of a stable subordinator without drift; this inverse is denoted by $E$ in \cite{CamilliDeMaio2019}. These dynamics involve only the clock $dL_t$.
The game is analyzed through a system of a Hamilton--Jacobi--Bellman equation and a Fokker--Planck equation with fractional time derivatives, and not through FBSDEs. Di Nunno and Haferkorn \cite{DiNunnoHaferkorn2017} study mean-field stochastic differential equations and mean-field BSDEs driven by time-changed Brownian and Poisson random measures. In their setting, the time changes are absolutely continuous with respect to the Lebesgue measure and independent of the noise, and the drift is integrated with respect to $dt$. They prove maximum principles for mean-field control problems. We compare their setting with ours in Remark \ref{R:dh}. A stochastic maximum principle for a time-changed mean field game is the subject of \cite{JinSong2024}. Mean-field stochastic differential equations and mean-field BSDEs driven by sub-diffusions, and the control of such equations, are studied in \cite{ZhangChenMFControl2026}. Linear-quadratic mean-field games driven by sub-diffusions are studied in \cite{ChenFengZhang2026}. Fully coupled MF-FBSDEs driven by sub-diffusions or by other time-changed Brownian motions are not treated in the works cited in this paragraph.

The goal of this paper is to develop a well-posedness theory, that is, a theory of existence, uniqueness and stability, for fully coupled MF-FBSDEs with random coefficients that are driven by the sub-diffusions $B_{L_t}$ described above and their delayed versions $B_{L_{(t-a)^+}}$, where the constant $a\ge0$ is the initial wake-up time of the sub-diffusion. To the best of our knowledge, a well-posedness theory for these equations has not been established before. The problem is not a routine combination of the Brownian mean-field theory and the sub-diffusion theory without mean-field terms. The presence of law dependence, of full forward-backward coupling, of a random operational clock, and of integrals with respect to both $dt$ and $dL_{(t-a)^+}$ leads to significant new challenges and to additional terms in the basic estimates.

For $0\le a<T<\infty$, we consider the following stochastic system on the time interval $[0,T]$. The process $X$ takes values in $\R^n$, the process $Y$ in $\R^p$, the process $Z$ in $\R^{p\times d}$, and $B$ is a $d$-dimensional Brownian motion. The dimensions $n$ and $p$ may differ. They are related through a matrix $G\in\R^{p\times n}$ of full rank in the monotonicity condition, as in \cite{BensoussanYamZhang2015}; see Section \ref{S3}. If $n=p$, we can simply take $G$ to be the identity matrix.
\begin{equation}\label{e:1.2}
\left\{
\begin{aligned}
dX_t&=b(\omega,t,X_t,Y_t,Z_t,\PP_{(X_t,Y_t,Z_t)})\,dt
+\de(\omega,t,X_t,Y_t,Z_t,\PP_{(X_t,Y_t,Z_t)})\dL\\
&\quad+\si(\omega,t,X_t,Y_t,Z_t,\PP_{(X_t,Y_t,Z_t)})\dB,\\
-dY_t&=g(\omega,t,X_t,Y_t,Z_t,\PP_{(X_t,Y_t,Z_t)})\,dt
+h(\omega,t,X_t,Y_t,Z_t,\PP_{(X_t,Y_t,Z_t)})\dL\\
&\quad-Z_t\dB,\\
X_0&=\xi,\qquad Y_T=\phi(\omega,X_T,\PP_{X_T}).
\end{aligned}
\right.
\end{equation}
Here $\PP_{\eta}$ denotes the law of a random vector $\eta$. Since $L_{(t-a)^+}=0$ for $t\le a$, the driving process $B_{L_{(t-a)^+}}$ vanishes on $[0,a]$ and starts to move only after time $a$. For this reason, we call $a$ the initial wake-up time of the sub-diffusion. See Section \ref{S3} for the precise formulation. We prove that \eqref{e:1.2} has a unique $L^2$ adapted solution on every finite horizon (Theorem \ref{T:main} and Corollary \ref{C:main}), and that this solution depends continuously on the initial datum and on the terminal function (Theorem \ref{T:stab}). The monotonicity condition extends that of \cite{BensoussanYamZhang2015} to the two clocks. In \cite{ZhangChenFBSDE2024}, the coefficients do not depend on laws, $b$ and $g$ do not depend on $Z$, the dimension is one, and the initial datum is deterministic. Our results remove all of these restrictions. In the Brownian case treated in \cite{BensoussanYamZhang2015}, the quadratic variation process of the driving noise is $t$. For the sub-diffusion $B_{L_{(t-a)^+}}$, it is the delayed inverse subordinator $L_{(t-a)^+}$. It introduces an operational clock that is in general different from the physical clock, and the path of this clock is measurable with respect to the initial $\si$-field of the filtration. Together with the dependence of $b$ and $g$ on $Z$ and the dependence of all coefficients on laws, these features lead to the following difficulties.
We describe each of them and explain how it is treated in this paper.
\begin{enumerate}
\item[\rm (i)] (Two clocks.) The system \eqref{e:1.2} has the two clocks $dt$ and $dL_{(t-a)^+}$. By \eqref{e:2.4}, $dL_{(t-a)^+}=\ka^{-1}\1_{\{R^a_t=0\}}\,dt$, so the second clock advances only on the event $\{R^a_t=0\}$, that is, when the sub-diffusion $B_{L_{(t-a)^+}}$ is active. Here $R^a_t:=a+S_{L_{(t-a)^+}}-t$ is the overshoot process, the time that the sub-diffusion needs to start moving again after time $t$; see \eqref{e:2.2}. We impose one monotonicity condition, \eqref{e:3.3}, in which the coefficients $\de$, $\si$ and $h$ of the integrals with respect to $dL_{(t-a)^+}$ and $dB_{L_{(t-a)^+}}$ are multiplied by the density $\ka^{-1}\1_{\{R^a_t=0\}}$ of $dL_{(t-a)^+}$ with respect to $dt$. Lemma \ref{L:4.5} integrates this condition in time.

\item[\rm (ii)] (The version of $Z$.) The second difficulty concerns the process $Z$, which is called the martingale integrand, or the control process, of the backward equation. As the integrand of a stochastic integral with respect to $B_{L_{(t-a)^+}}$, the process $Z$ is determined only $dL_{(t-a)^+}\otimes d\PP$-almost everywhere. Here $dL_{(t-a)^+}\otimes d\PP$ denotes the measure $A\mapsto\EE\bigl[\int_0^T\1_A(\omega,t)\dL\bigr]$ on $\Omega\times[0,T]$. To make the coefficients $b$ and $g$ of the integrals with respect to $dt$ depend unambiguously on $Z$, we select the normalized version $Z_t=\1_{\{R_t^a=0\}}Z_t$, $dt\otimes d\PP$-almost everywhere. Hence $Z_t=0$ on the inactive set $\{R_t^a>0\}$, and $Z_t$ may be nonzero only on the active set $\{R_t^a=0\}$. On the inactive set, $b(t,X_t,Y_t,0,\PP_{(X_t,Y_t,Z_t)})$ and $g(t,X_t,Y_t,0,\PP_{(X_t,Y_t,Z_t)})$ need not vanish. The law $\PP_{(X_t,Y_t,Z_t)}$ is the joint law over the whole sample space, and in general it cannot be replaced by $\PP_{(X_t,Y_t,0)}$, even at sample points with $R_t^a>0$. In particular, $X$ and $Y$ are not restricted to the active set. The normalization is built into the solution space \eqref{e:4.1}, and it yields the identity \eqref{e:3.6} between the integrals of $|Z|^2$ with respect to $dt$ and with respect to $dL_{(t-a)^+}$.
\item[\rm (iii)] (Dependence on laws.) Because the coefficients depend on laws, the difference of two solutions involves the $2$-Wasserstein distance between their laws, which is defined in Section \ref{S3}. By \eqref{e:3.2}, this distance is bounded by the square root of the second moment of the difference of the two solutions. The laws of the solutions depend on their values on both events $\{R^a_t>0\}$ and $\{R^a_t=0\}$. For this reason, the monotonicity condition \eqref{e:3.3} is required for expectations over the whole sample space, and not pointwise or separately on each of the two events; see Remark \ref{R:weak}(i).
\item[\rm (iv)] (Random operational time.) The fourth difficulty comes from the filtration. Let $\{\sG^L_t\}$ be the natural augmented filtration of $L$, defined in Section \ref{S2}. Then $\sG^L_{T-a}$ contains the information of the path of $L$ on $[0,T-a]$. By the construction of the filtration, $\sG^L_{T-a}$ is contained in the initial $\si$-field $\wt\sF^a_0$; see \eqref{e:2.1} and \eqref{e:2.1b}. Hence the random variables $L_{(t-a)^+}$, $t\in[0,T]$, are $\wt\sF^a_0$-measurable, and if $\nu\ne0$, then $\wt\sF^a_0$ is not trivial. We carry out the whole argument in the filtration $\{\wt\sF^a_t\}$, in which the martingale representation theorem \cite[Theorem 1.1]{ZhangChenMRT2026} holds. This theorem provides the process $Z$ in the solution of the linear system with which the method of continuation starts, and this solution is used in all later steps of the method. If $S_t=t$ and $a=0$, then \cite[Theorem 1.1]{ZhangChenMRT2026} reduces to the classical martingale representation theorem for Brownian motion. This linear system is solved by the integrating factor method and the martingale representation theorem, with the help of $e^{-(t+L_{(t-a)^+})}$ and the pseudo-inverse $G^+$ of the matrix $G$ (Lemma \ref{L:4.6}).
\item[\rm (v)] (Uniform step size.) We combine the results described in (i)--(iv) in the method of continuation, which extends the solvability of a family of systems from one value of a parameter $\la\in[0,1]$ to larger values; see \eqref{e:4.4}. The length of each extension step must not depend on the current value of $\la$. An explicit step size is given in Lemma \ref{L:step}. The step size depends only on the horizon $T$, on the drift $\ka$, on the Lipschitz and monotonicity constants of the coefficients, and on the matrix $G$ through the operator norms of $G$ and of its pseudo-inverse.
\item[\rm (vi)] (Degenerate monotonicity and different dimensions.) As in \cite{BensoussanYamZhang2015}, the monotonicity condition may be degenerate. Let $(\Delta X,\Delta Y,\Delta Z)$ be the difference of two solutions, and let $G^{\mathrm{tr}}$ be the transpose of $G$. The monotonicity condition controls either $G^{\mathrm{tr}}\Delta Y$ and $G^{\mathrm{tr}}\Delta Z$, or $G\Delta X$. If it controls $G^{\mathrm{tr}}\Delta Y$ and $G^{\mathrm{tr}}\Delta Z$, we assume $n\ge p$, and $\Delta X$ is bounded by a forward Gronwall estimate. If it controls $G\Delta X$, we assume $n\le p$ and strict monotonicity of the terminal function, and $\Delta Y$ and $\Delta Z$ are bounded by a backward Gronwall estimate. Both estimates are given in Lemma \ref{L:apriori}. The step size of the method of continuation then depends on $T$.
\end{enumerate}

The main contributions of this paper are as follows.
\begin{enumerate}
\item[\rm (i)] We prove the well-posedness of fully coupled MF-FBSDEs driven by sub-diffusions with random coefficients, with random initial data, and with dependence of all coefficients on the law of the whole triple $(X,Y,Z)$. The dimensions $n$ and $p$ of $X$ and $Y$ may differ.
\item[\rm (ii)] The coefficients $b$ and $g$ of the integrals with respect to $dt$ may depend on $Z$. The dependence of $b$ and $g$ on $Z$ is new even without mean-field dependence, because $b$ and $g$ do not depend on $Z$ in \cite{ZhangChenFBSDE2024}.
\item[\rm (iii)] The monotonicity condition \eqref{e:3.3} is weaker than the pointwise conditions in \cite{ZhangChenFBSDE2024}; see Remark \ref{R:3.2}(ii). It is required only in expectation, it combines the coefficients $b$ and $g$ of the integrals with respect to $dt$ with the coefficients $\de$, $\si$ and $h$ of the integrals with respect to $dL_{(t-a)^+}$ and $dB_{L_{(t-a)^+}}$, and it may be degenerate. In particular, $\si$ need not depend on $Z$; see Remark \ref{R:weak}(iii).
\item[\rm (iv)] The step size in the method of continuation is explicit and does not depend on the current value of the parameter $\la$ (Lemma \ref{L:step}). We also prove stability with respect to the initial datum and the terminal function (Theorem \ref{T:stab}), and we consider the reversed monotonicity conditions (Remark \ref{R:4.10}).
\item[\rm (v)] The mean-field Brownian model is the particular case $S_t=t$ and $a=0$ of our results. In this case, $\ka=1$, $\nu=0$, $L_t=t$ and $B_{L_t}=B_t$, and the system \eqref{e:1.2} is the Brownian MF-FBSDE with drift coefficients $b+\de$ and $g+h$ and diffusion coefficient $\si$. Our hypothesis is weaker than the condition (A1) of \cite{BensoussanYamZhang2015}, so that our existence and uniqueness result contains \cite[Theorem 2]{BensoussanYamZhang2015} as a special case; see Remark \ref{R:3.2}(iii).
\end{enumerate}

We now explain the motivation for the study of \eqref{e:1.2}. Many stochastic systems involve two clocks. The physical clock $dt$ measures calendar time. Interest accrues, deadlines are fixed and discounting takes place on this clock. The operational clock $dL_{(t-a)^+}$, called market time in finance, advances only while the system is active. In a financial market, trading, price corrections and excess returns follow market time, and they pause during periods of low activity. A typical example is the sub-diffusive Black--Scholes model of \cite{ZhangChenBS2026}, which is designed for bear markets. In this model, the price $Q_t$ of a stock satisfies
\[
dQ_t=Q_t\bigl(r_t\,dt+\bar\mu_t\,dL_{(t-a)^+}+\si_t\,dB_{L_{(t-a)^+}}\bigr),
\]
where $r_t$ is the interest rate, $\bar\mu_t$ is the excess appreciation rate and $\si_t$ is the volatility. The interest accrues in physical time, while the excess return and the noise accumulate only in market time. As pointed out in \cite[Section 1]{ZhangChenBS2026}, these dynamics are in general not a time change of the classical Black--Scholes model, because the integrals with respect to $dt$ and the integrals with respect to $dL_{(t-a)^+}$ evolve on different time scales. The system \eqref{e:1.2} also contains both clocks; see also \cite[Section 1]{ChenFengZhang2026}.

Fully coupled MF-FBSDEs driven by sub-diffusions arise naturally in systems with these two clocks. In pricing and hedging, the forward equation describes the state process, such as a stock price process or a wealth process. The backward equation describes the value process and the hedging strategy of a contingent claim; see \cite[Section 5]{ZhangChenBS2026}. The two equations are coupled when the state process depends on the value process, for instance when the trading of a large investor influences prices; see \cite{CvitanicMa1996} for the Brownian case. Mean-field terms appear when many investors interact through the distribution of their wealth or positions. Moreover, the stochastic maximum principle for a controlled mean-field system driven by a sub-diffusion produces an adjoint backward equation. This adjoint equation is coupled to the state equation through the optimal control and through laws; see \cite{ZhangChenSMP2024,ZhangChenMFControl2026} and, in the Brownian case, \cite{CarmonaDelarue2013,BensoussanYamZhang2015}. The coupled systems that arise in pricing, in hedging and in stochastic control are of the form \eqref{e:1.2}. Existence, uniqueness and stability of their solutions are therefore prerequisites for pricing, hedging and control in markets with periods of low activity.

A particular linear system of the type \eqref{e:1.2} arises in the linear-quadratic mean-field game driven by sub-diffusions studied in \cite{ChenFengZhang2026}. We compare that system and its treatment with the general theory of this paper in Remark \ref{R:lq}.

The rest of this paper is organized as follows. Section \ref{S2} recalls facts about inverse subordinators and sub-diffusions. Section \ref{S3} formulates the problem and states the standing hypothesis. Section \ref{S4} proves existence and uniqueness by the method of continuation. Section \ref{S5} proves the stability result.

Throughout the paper, $:=$ means definition, and $\1_A$ is the indicator function of a set $A$. For $u,v\in\R$, $u\wedge v:=\min\{u,v\}$, $u\vee v:=\max\{u,v\}$ and $u^+:=u\vee0$. For a stochastic process $x$, we write $x_t$ for its value at time $t$. For a process $\ell$, the integral $\int_0^t\ell_s\,dL_{(s-a)^+}$ is the Lebesgue--Stieltjes integral with respect to the continuous nondecreasing function $s\mapsto L_{(s-a)^+}$, and $\int_0^t\ell_s\,dB_{L_{(s-a)^+}}$ is the It\^o integral with respect to the martingale $B_{L_{(t-a)^+}}$; see Section \ref{S2}. We write $\langle\cdot,\cdot\rangle$ and $|\cdot|$ for the Euclidean inner product and norm on $\R^k$, $k\ge1$. For matrices $z_1,z_2\in\R^{k\times d}$ we write $\langle z_1,z_2\rangle:=\operatorname{tr}(z_1^{\mathrm{tr}}z_2)$ and $|z_1|:=\langle z_1,z_1\rangle^{1/2}$, where $z_1^{\mathrm{tr}}$ is the transpose of $z_1$ and $\operatorname{tr}$ denotes the trace. For $k\ge1$, $\cP_2(\R^k)$ is the set of probability measures on $\R^k$ with finite second moment. For a $\si$-field $\mathcal H\subset\sF$, $L^2(\Omega,\mathcal H,\PP;\R^k)$ is the space of $\R^k$-valued $\mathcal H$-measurable random variables with finite second moment. Constants whose values are not important are denoted by $C$ or $C_1,C_2,\dots$, and their dependence on the parameters is indicated.

\section{Preliminaries on sub-diffusions}\label{S2}

In this section we recall some facts from \cite{ZhangChenSMP2024, ZhangChenMRT2026}. Let $(\Omega,\sF,\PP)$ be a complete probability space. On it, let $S$ be a subordinator with positive drift $\ka>0$ and L\'evy measure $\nu$, let $L$ be its inverse \eqref{e:1.1}, and let $B$ be a $d$-dimensional Brownian motion that is independent of $S$ and starts at the origin.

All filtrations below are indexed by $t\in[0,\infty)$ or by $t\in[0,T]$. For a filtration $\{\mathcal H_t\}$, a process $\ell$ on $\Omega\times[0,T]$ is called $\{\mathcal H_t\}$-progressively measurable if, for every $t\in[0,T]$, its restriction to $\Omega\times[0,t]$ is $\mathcal H_t\otimes\mathcal B([0,t])$-measurable, where $\mathcal B([0,t])$ is the Borel $\si$-field. The progressive $\si$-field is the $\si$-field on $\Omega\times[0,T]$ generated by the progressively measurable processes. An adapted process with right continuous paths is progressively measurable. For a $\{\mathcal H_t\}$-stopping time $\tau$, the $\si$-field of events prior to $\tau$ is $\mathcal H_\tau:=\{A\in\mathcal H_\infty:\ A\cap\{\tau\le r\}\in\mathcal H_r\text{ for all }r\ge0\}$, where $\mathcal H_\infty$ is the $\si$-field generated by $\bigcup_{r\ge0}\mathcal H_r$.

Let $\{\sG^B_t\}$ be the natural augmented filtration of $B$. That is, $\sG^B_t:=\sG^{B,0}_{t+}\vee\sN$, where $\sG^{B,0}_t$ is the $\si$-field generated by $\{B_s;\, s\in[0,t]\}$, $\sG^{B,0}_{t+}:=\bigcap_{s>t}\sG^{B,0}_s$, and $\sN$ is the family of $\PP$-null sets of $\sF$. The filtration $\{\sG^B_t\}$ is right continuous. Let $\{\sG^L_t\}$ be the natural augmented filtration of the inverse subordinator $L$, defined in the same way with $L$ in place of $B$.

Fix $0\le a<T<\infty$. Set $\wt\sG^B_t:=\sG^B_t\vee\sG^L_{T-a}$ for $t\ge0$ and
\begin{equation}\label{e:2.1}
\wt\sF^a_t:=\wt\sG^B_{L_{(t-a)^+}}\quad\text{for } 0\le t\le T.
\end{equation}
This is the filtration introduced in \cite[Section 2]{ZhangChenMRT2026}. For $t\in[0,T]$, the random variable $L_{(t-a)^+}$ is $\sG^L_{T-a}$-measurable and $\sG^L_{T-a}\subset\wt\sG^J$, so $L_{(t-a)^+}$ is a $\{\wt\sG^B_t\}$-stopping time, and $\wt\sF^a_t$ in \eqref{e:2.1} is the $\si$-field of events prior to this stopping time. Since $B$ and $L$ are independent, $B$ is a $\{\wt\sG^B_t\}$-Brownian motion, in particular a $\{\wt\sG^B_t\}$-martingale. Hence $\{B_{L_{(t-a)^+}};\, 0\le t\le T\}$ is a continuous square integrable $\{\wt\sF^a_t\}$-martingale. Its components have quadratic variation $L_{(t-a)^+}$ and vanishing cross variations. The filtration $\{\wt\sF^a_t\}_{t\in[0,T]}$ is right continuous by the argument in \cite[Section 2]{ZhangChenMRT2026}, and it is complete because $\sN\subset\wt\sF^a_t$ for all $t$. Thus it satisfies the usual conditions. Since $L_{(t-a)^+}=0$ for $t\le a$, $\wt\sF^a_t=\wt\sG^J=\sG^J\vee\sG^L_{T-a}$ for $t\le a$. Every event in $\sG^J$ has probability $0$ or $1$, and $\sN\subset\sG^L_{T-a}$, so that $\sG^J\subset\sG^L_{T-a}$. Hence
\begin{equation}\label{e:2.1b}
\wt\sF^a_t=\wt\sF^a_0=\sG^L_{T-a}\qquad\text{for } t\in[0,a].
\end{equation}
Thus, if $\nu\ne0$, $\wt\sF^a_0$ is not trivial. An $\wt\sF^a_0$-measurable initial datum may depend on the path of $L$ on $[0,T-a]$, and expectations conditional on $\wt\sF^a_0$ do not in general reduce to expectations. As in \cite{ZhangChenMRT2026}, let $\{\sF^{a,\prime}_t\}_{t\ge0}$ be the natural augmented filtration of the sub-diffusion $\{B_{L_{(t-a)^+}};\,t\ge0\}$. Then $\sF^{a,\prime}_t\subset\wt\sF^a_t$ for $0\le t\le T$. We use the larger filtration $\{\wt\sF^a_t\}$ because the martingale representation theorem \cite[Theorem 1.1]{ZhangChenMRT2026} holds with respect to it. With this theorem in place of \cite[Theorem 4.1]{ZhangChenSMP2024}, the BSDE theory of \cite[Section 4]{ZhangChenSMP2024} also holds with respect to $\{\wt\sF^a_t\}$; see \cite[Section 3]{ZhangChenMRT2026} and \cite[Theorem 3.4]{ZhangChenGeneralSMP2026}.

For $a\ge0$, define the overshoot process
\begin{equation}\label{e:2.2}
R^a_t:=a+S_{L_{(t-a)^+}}-t\qquad\text{for }t\ge0.
\end{equation}
By \cite[Theorem 3.1]{ZhangChenSMP2024}, which is stated for $d=1$ but whose proof applies to every $d\ge1$, the pair $(B_{L_{(t-a)^+}},R^a_t)$, $t\ge0$, is a time-homogeneous Markov process, although $B_{L_{(t-a)^+}}$ alone is not if $\nu\ne0$. The value $R^a_t$ is the time that the sub-diffusion $B_{L_{(t-a)^+}}$ needs to wake up after time $t$. In particular, $R^a_0=a$ is the initial wake-up time. If $\nu\ne0$, then $\{R^a_t>0\}$ has positive probability for every $t>a$. On the event $\{R^a_t>0\}$, $L_{(s-a)^+}$ and $B_{L_{(s-a)^+}}$ stay constant for $s\in[t,t+R^a_t]$. The process $t\mapsto R^a_t$ is right continuous, so $(\omega,t)\mapsto\Rz$ is jointly measurable. Moreover, $\{R^a_t=0\}=\emptyset$ for $t<a$, because $R^a_t=a-t$ for such $t$. For $t\ge a$, the identity $R^a_t=0$ means $S_{L_{t-a}}=t-a$. Since $S$ is strictly increasing and right continuous, this holds if and only if $L$ is strictly increasing immediately after the time $t-a$. Hence, for every $t\ge0$ and every $\omega$,
\[
\{R^a_t=0\}=\bigcap_{\epsilon\in\mathbb Q,\,\epsilon>0}\{L_{(t+\epsilon-a)^+}>L_{(t-a)^+}\};
\]
see \cite[(3.1)]{ZhangChenMRT2026}. The identity above has two consequences. First, $\{R^a_t=0\}\in\sF^{a,\prime}_t$ for every $t\ge0$, because $L_{(r-a)^+}$ is $\sF^{a,\prime}_r$-measurable (it is the quadratic variation of the sub-diffusion) and $\{\sF^{a,\prime}_t\}$ is right continuous. In particular, $\{R^a_t=0\}\in\wt\sF^a_t$ for $t\in[0,T]$. Second, for $t\in[a,T)$ it suffices to take $\epsilon<T-t$ in the intersection. Hence $\{R^a_t=0\}\in\sG^L_{T-a}\subset\wt\sF^a_0$ for $t\in[0,T)$. Since $L$ has continuous paths, $(\omega,t)\mapsto\Rz$ is measurable with respect to $\sG^L_{T-a}\otimes\mathcal B([0,T))$. Together with $\{R^a_T=0\}\in\wt\sF^a_T$, this shows that the process $\Rz$, $t\in[0,T]$, is $\{\wt\sF^a_t\}$-progressively measurable. We call $\{R^a_t=0\}$ the active set and $\{R^a_t>0\}$ the inactive set at time $t$.

Since $S$ has positive drift $\ka>0$, we have $S_r\ge\ka r$ for all $r\ge0$, and hence $L_{t+s}-L_t\le s\ka^{-1}$ for all $t,s\ge0$. Consequently \cite[(1.1)]{ZhangChenSMP2024}, almost surely,
\begin{equation}\label{e:2.3}
\frac{dL_t}{dt}\ \text{exists and}\quad 0\le\frac{dL_t}{dt}\le\ka^{-1}\quad\text{for almost every } t>0.
\end{equation}
By \cite[Proposition 3.2]{ZhangChenSMP2024}, almost surely,
\begin{equation}\label{e:2.4}
\frac{d L_{(t-a)^+}}{dt}=\ka^{-1}\,\Rz\quad\text{for almost every } t>0.
\end{equation}

The following consequence of \eqref{e:2.4} will be used repeatedly. Let $F$ be a nonnegative $\mathcal B([0,T])\otimes\sF$-measurable process. By \eqref{e:2.4} and the Tonelli theorem,
\begin{equation}\label{e:2.5}
\EE\Bigl[\int_0^T F_t\dL\Bigr]=\ka^{-1}\int_0^T\EE\bigl[F_t\Rz\bigr]\,dt\le\ka^{-1}\,\EE\Bigl[\int_0^T F_t\,dt\Bigr] .
\end{equation}
Both sides of \eqref{e:2.5} may be infinite. If in addition $F_t=\Rz F_t$ for almost every $t\in[0,T]$, almost surely, then the inequality in \eqref{e:2.5} is an equality:
\begin{equation}\label{e:2.6}
\EE\Bigl[\int_0^T F_t\dL\Bigr]=\ka^{-1}\,\EE\Bigl[\int_0^T F_t\,dt\Bigr] .
\end{equation}
By the Fubini theorem, the identity $\EE\bigl[\int_0^TF_t\dL\bigr]=\ka^{-1}\int_0^T\EE[F_t\Rz]\,dt$ in \eqref{e:2.5} also holds for real-valued $F$ with $\EE\bigl[\int_0^T|F_t|\dL\bigr]<\infty$.

\section{Problem formulation}\label{S3}

Fix $0\le a<T<\infty$. Fix integers $n,p\ge1$, and recall that $d$ is the dimension of $B$. The forward process $X$ takes values in $\R^n$, the backward process $Y$ in $\R^p$, and the process $Z$ in $\R^{p\times d}$. For $\xi\in L^2(\Omega,\wt\sF^a_0,\PP;\R^n)$ we consider the MF-FBSDE
\begin{equation}\label{e:3.1}
\left\{
\begin{aligned}
dX_t&=b(\omega,t,X_t,Y_t,Z_t,\PP_{(X_t,Y_t,Z_t)})\,dt
+\de(\omega,t,X_t,Y_t,Z_t,\PP_{(X_t,Y_t,Z_t)})\dL\\
&\quad+\si(\omega,t,X_t,Y_t,Z_t,\PP_{(X_t,Y_t,Z_t)})\dB,\\
-dY_t&=g(\omega,t,X_t,Y_t,Z_t,\PP_{(X_t,Y_t,Z_t)})\,dt
+h(\omega,t,X_t,Y_t,Z_t,\PP_{(X_t,Y_t,Z_t)})\dL\\
&\quad-Z_t\dB,\\
X_0&=\xi,\qquad Y_T=\phi(\omega,X_T,\PP_{X_T}),\qquad t\in[0,T].
\end{aligned}
\right.
\end{equation}
Here $\PP_{(X_t,Y_t,Z_t)}\in\cP_2(\R^n\times\R^p\times\R^{p\times d})$ and $\PP_{X_T}\in\cP_2(\R^n)$ are the laws of $(X_t,Y_t,Z_t)$ and of $X_T$. The coefficients are the maps
\begin{align*}
b,\de&:\ \Omega\times[0,T]\times\R^n\times\R^p\times\R^{p\times d}\times\cP_2(\R^n\times\R^p\times\R^{p\times d})\to\R^n,\\
\si&:\ \Omega\times[0,T]\times\R^n\times\R^p\times\R^{p\times d}\times\cP_2(\R^n\times\R^p\times\R^{p\times d})\to\R^{n\times d},\\
g,h&:\ \Omega\times[0,T]\times\R^n\times\R^p\times\R^{p\times d}\times\cP_2(\R^n\times\R^p\times\R^{p\times d})\to\R^p,\\
\phi&:\ \Omega\times\R^n\times\cP_2(\R^n)\to\R^p .
\end{align*}

We assume that for each fixed value of the remaining arguments, $(\omega,t)\mapsto b$, $g$, $\de$, $\si$, $h$ are $\{\wt\sF^a_t\}$-progressively measurable processes on $\Omega\times[0,T]$, and $\omega\mapsto\phi$ is $\wt\sF^a_T$-measurable. Further conditions on the coefficients are imposed in Hypothesis \ref{H:3.1}. We usually drop $\omega$ from the notation. The precise notion of solution of \eqref{e:3.1} is given in Definition \ref{D:4.2}.

We write $\LL^2_a([0,T];dt;\R^k)$ for the set of $\R^k$-valued $\{\wt\sF^a_t\}$-progressively measurable processes $\ell$ with $\EE\bigl[\int_0^T|\ell_t|^2dt\bigr]<\infty$, and $\LL^2_a([0,T];dL;\R^k)$ for the set of such processes with $\EE\bigl[\int_0^T|\ell_t|^2\dL\bigr]<\infty$. The subscript $a$ refers to the filtration $\{\wt\sF^a_t\}$, and the symbol $dL$ in this notation stands for $dL_{(t-a)^+}$. Processes that agree $dt\otimes d\PP$-almost everywhere, respectively $dL_{(t-a)^+}\otimes d\PP$-almost everywhere, are identified. By \eqref{e:2.5}, $\LL^2_a([0,T];dt;\R^k)\subset\LL^2_a([0,T];dL;\R^k)$. We write $\LL^2_a([0,T];dt)$ when the dimension $k$ is clear from the context.

Let $\ell\in\LL^2_a([0,T];dL;\R^k)$. By \eqref{e:2.4}, almost surely,
\[
\int_0^T\1_{\{R^a_s\neq0\}}|\ell_s|^2\dLs=\ka^{-1}\int_0^T\1_{\{R^a_s\ne0\}}\1_{\{R^a_s=0\}}|\ell_s|^2\,ds=0 .
\]
 Hence $\1_{\{R^a_s\ne0\}}\ell_s=0$ for $dL_{(s-a)^+}$-almost every $s$, almost surely, and, almost surely for all $t\in[0,T]$,
\begin{equation}\label{e:3.2b}
\int_0^t\ell_s\dLs=\int_0^t\1_{\{R^a_s=0\}}\ell_s\dLs
\quad\text{and}\quad
\int_0^t\ell_s\dBs=\int_0^t\1_{\{R^a_s=0\}}\ell_s\dBs,
\end{equation}
where the second identity follows from the It\^o isometry. Thus every integrand $\ell$ of an integral with respect to $dL_{(t-a)^+}$ or $dB_{L_{(t-a)^+}}$ may be replaced by $\Rz\ell_t$ without changing the equations. By \eqref{e:2.6}, $\Rz\ell_t$ belongs to $\LL^2_a([0,T];dt;\R^k)$ with $\EE\bigl[\int_0^T|\Rz\ell_t|^2dt\bigr]=\ka\,\EE\bigl[\int_0^T|\ell_t|^2\dL\bigr]$.

For $\mu_1,\mu_2\in\cP_2(\R^k)$, the $2$-Wasserstein distance is
\[
\cW_2(\mu_1,\mu_2):=\inf\Bigl\{\Bigl(\int_{\R^k\times\R^k}|x-y|^2\,\pi(dx,dy)\Bigr)^{1/2}:\ \pi\in\cP_2(\R^k\times\R^k)\text{ has marginals }\mu_1\text{ and }\mu_2\Bigr\}.
\]
Let $\eta_1$ and $\eta_2$ be $\R^k$-valued random vectors on $(\Omega,\sF,\PP)$ with laws $\mu_1$ and $\mu_2$. The law of $(\eta_1,\eta_2)$ is an admissible $\pi$, and the Cauchy--Schwarz inequality gives
\begin{equation}\label{e:3.2}
|\EE[\eta_1]-\EE[\eta_2]|\le\cW_2(\mu_1,\mu_2)\le\bigl(\EE[|\eta_1-\eta_2|^2]\bigr)^{1/2}.
\end{equation}
We write $\mu_{\bzero}$ for the Dirac measure at the origin $\bzero$ of the relevant Euclidean space. For $\mu\in\cP_2(\R^k)$ with $\mu=\PP_\eta$ we have $\cW_2^2(\mu,\mu_{\bzero})=\EE[|\eta|^2]$.

Hypothesis \ref{H:3.1}(iii) and (iv) below assume the existence of a matrix $G\in\R^{p\times n}$ of full rank, that is, of rank $n\wedge p$. The matrix $G$ relates $X$ and $Y$, which may have different dimensions: it maps $\R^n$ to $\R^p$, so that $GX$ has the dimension of $Y$. If $n=p$, we can simply take $G$ to be the identity matrix $I$. We first fix notation for a general matrix $G$. We write $G^{\mathrm{tr}}$ for its transpose. For $G$ and for the matrix $G^+$ defined below, $|G|$ and $|G^+|$ denote the operator norms, that is, $|G|=\sup\{|Gx|:\ |x|=1\}$ and $|G^+|=\sup\{|G^+y|:\ |y|=1\}$.

The \emph{Moore--Penrose pseudo-inverse} of $G$ is the unique matrix $G^+\in\R^{n\times p}$ such that $GG^+G=G$, $G^+GG^+=G^+$, and both $GG^+$ and $G^+G$ are symmetric. Geometrically, $G$ maps the range of $G^{\mathrm{tr}}$ one-to-one onto the range of $G$, the matrix $G^+$ is the inverse of this map, and $G^+$ vanishes on the orthogonal complement of the range of $G$. Since $G$ has full rank,
\[
G^+=G^{\mathrm{tr}}(GG^{\mathrm{tr}})^{-1}\ \text{ if }n\ge p,\qquad
G^+=(G^{\mathrm{tr}}G)^{-1}G^{\mathrm{tr}}\ \text{ if }n<p .
\]
Set $\Pi:=GG^+\in\R^{p\times p}$. Then $\Pi$ is the orthogonal projection of $\R^p$ onto the range of $G$, and
\[
\Pi G=G,\qquad(I-\Pi)G=0,\qquad G^{\mathrm{tr}}(I-\Pi)=0,\qquad G^+\Pi=G^+ .
\]
The matrices $G$, $G^{\mathrm{tr}}$ and $G^+$ act on the columns of matrices in $\R^{n\times d}$ and $\R^{p\times d}$. Since $G^{\mathrm{tr}}=G^{\mathrm{tr}}\Pi$, we have
\begin{equation}\label{e:3.0}
|G^{\mathrm{tr}}v|\le|G|\,|\Pi v|\qquad\text{for all }v\in\R^p\text{ or }v\in\R^{p\times d}.
\end{equation}
Moreover,
\begin{equation}\label{e:3.0b}
\begin{aligned}
|v|&\le|G^+|\,|G^{\mathrm{tr}}v|\quad\text{for all }v\in\R^p\text{ or }v\in\R^{p\times d},&&\text{if }n\ge p,\\
|x|&\le|G^+|\,|Gx|\quad\text{for all }x\in\R^n,&&\text{if }n\le p .
\end{aligned}
\end{equation}
Indeed, if $n\ge p$, then $\Pi=I$, and since $\Pi$ is symmetric, $v=\Pi v=(G^+)^{\mathrm{tr}}G^{\mathrm{tr}}v$. If $n\le p$, then $G^+G=I$, so that $x=G^+Gx$. For $G=I$, we have $G^{\mathrm{tr}}=G^+=\Pi=I$ and $|G|=|G^+|=1$, so that the conditions below contain no matrix.

\begin{hypothesis}\label{H:3.1}
\begin{enumerate}
\item[\rm (i)] (Integrability.)
\begin{align*}
&\EE\Bigl[\int_0^T\Bigl(|b(t,\bzero,\bzero,\bzero,\mu_{\bzero})|^2+|g(t,\bzero,\bzero,\bzero,\mu_{\bzero})|^2\Bigr)dt\Bigr]\\
&\quad+\EE\Bigl[\int_0^T\Bigl(|\de(t,\bzero,\bzero,\bzero,\mu_{\bzero})|^2+|\si(t,\bzero,\bzero,\bzero,\mu_{\bzero})|^2+|h(t,\bzero,\bzero,\bzero,\mu_{\bzero})|^2\Bigr)\dL\Bigr]\\
&\quad+\EE[|\phi(\bzero,\mu_{\bzero})|^2]<\infty .
\end{align*}
\item[\rm (ii)] (Lipschitz continuity.) There are a constant $K>0$ and a set $\Omega_0\in\sF$ with $\PP(\Omega_0)=1$ such that for every $\omega\in\Omega_0$, $t\in[0,T]$, $x_i\in\R^n$, $y_i\in\R^p$, $z_i\in\R^{p\times d}$, $\mu_i\in\cP_2(\R^n\times\R^p\times\R^{p\times d})$ and $\bar\mu_i\in\cP_2(\R^n)$, $i=1,2$,
\begin{align*}
|\psi(t,x_1,y_1,z_1,\mu_1)-\psi(t,x_2,y_2,z_2,\mu_2)|
&\le K\bigl(|x_1-x_2|+|y_1-y_2|+|z_1-z_2|+\cW_2(\mu_1,\mu_2)\bigr),\\
|\phi(x_1,\bar\mu_1)-\phi(x_2,\bar\mu_2)|
&\le K\bigl(|x_1-x_2|+\cW_2(\bar\mu_1,\bar\mu_2)\bigr).
\end{align*}
Here the first inequality is required for $\psi=b,g,\de,\si,h$.
\item[\rm (iii)] (Monotonicity.) There are a matrix $G\in\R^{p\times n}$ of full rank and constants $\beta_1,\beta_2\ge0$ such that the following inequality holds for every $t\in[0,T)$, all $X_1,X_2\in L^2(\Omega,\wt\sF^a_t,\PP;\R^n)$, all $Y_1,Y_2\in L^2(\Omega,\wt\sF^a_t,\PP;\R^p)$ and all $Z_1,Z_2\in L^2(\Omega,\wt\sF^a_t,\PP;\R^{p\times d})$ with $Z_i=\Rz Z_i$ for $i=1,2$. Set $\Theta_i:=(X_i,Y_i,Z_i)$, $\psi_i:=\psi(t,\Theta_i,\PP_{\Theta_i})$ for $\psi=b,g,\de,\si,h$, and $\Delta\psi:=\psi_1-\psi_2$, $\Delta X:=X_1-X_2$, $\Delta Y:=Y_1-Y_2$, $\Delta Z:=Z_1-Z_2$. Then
\begin{align}
&\EE\bigl[\langle\Delta b,G^{\mathrm{tr}}\Delta Y\rangle-\langle\Delta g,G\Delta X\rangle\bigr]\nonumber\\
&\quad+\ka^{-1}\,\EE\Bigl[\Rz\bigl\{\langle\Delta\si,G^{\mathrm{tr}}\Delta Z\rangle+\langle\Delta\de,G^{\mathrm{tr}}\Delta Y\rangle-\langle\Delta h,G\Delta X\rangle\bigr\}\Bigr]\nonumber\\
&\qquad\le-\beta_1\,\EE\bigl[|G\Delta X|^2\bigr]-\beta_2\Bigl(\EE\bigl[|G^{\mathrm{tr}}\Delta Y|^2\bigr]+\ka^{-1}\,\EE\bigl[|G^{\mathrm{tr}}\Delta Z|^2\bigr]\Bigr).\label{e:3.3}
\end{align}
\item[\rm (iv)] (Monotonicity of the terminal function.) With the matrix $G$ of (iii), there is a constant $\al\ge0$ such that for all $X_1,X_2\in L^2(\Omega,\wt\sF^a_T,\PP;\R^n)$,
\begin{equation}\label{e:3.5}
\EE\bigl[\bigl\langle\phi(X_1,\PP_{X_1})-\phi(X_2,\PP_{X_2}),\,G(X_1-X_2)\bigr\rangle\bigr]\ge\al\,\EE\bigl[|G(X_1-X_2)|^2\bigr].
\end{equation}
\item[\rm (v)] (Non-degeneracy.) One of the following two conditions holds.
\begin{enumerate}
\item[\rm (a)] $n\ge p$ and $\beta_2>0$.
\item[\rm (b)] $n\le p$, $\beta_1>0$ and $\al>0$.
\end{enumerate}
\end{enumerate}
\end{hypothesis}

\begin{remark}\label{R:3.2}
\begin{enumerate}
\item[\rm (i)] Let $\theta=(x,y,z)$ be a progressively measurable process with $\EE[|\theta_t|^2]<\infty$ for almost every $t$. We explain why $(\omega,t)\mapsto\psi(\omega,t,\theta_t,\PP_{\theta_t})$ is progressively measurable for $\psi=b,g,\de,\si,h$. By assumption, $\psi$ is progressively measurable in $(\omega,t)$ when $(x,y,z,\mu)$ is fixed, and by Hypothesis \ref{H:3.1}(ii) it is continuous in $(x,y,z,\mu)$ for $\omega\in\Omega_0$. Since the filtration is complete, we may set $\psi:=\bzero$ for $\omega\notin\Omega_0$. Hence $\psi$ is measurable with respect to the product of the progressive $\si$-field and the Borel $\si$-field of $\R^n\times\R^p\times\R^{p\times d}\times\cP_2(\R^n\times\R^p\times\R^{p\times d})$. It remains to show that $t\mapsto\PP_{\theta_t}$ is a Borel measurable map from $[0,T]$ to $(\cP_2(\R^n\times\R^p\times\R^{p\times d}),\cW_2)$. For every bounded continuous function $f$, the map $t\mapsto\EE[f(\theta_t)]=\int f\,d\PP_{\theta_t}$ is measurable by the Fubini theorem. These maps generate the Borel $\si$-field of $(\cP_2(\R^k),\cW_2)$, by the Lusin--Souslin theorem, because the topology of $\cW_2$ is Polish and finer than the weak topology.

\item[\rm (ii)] (Comparison with \cite{ZhangChenFBSDE2024}.) Suppose that $n=p=d=1$ and $G=1$, that none of the coefficients depends on the measure argument, that $b$ and $g$ do not depend on $z$, and that $\phi$ does not depend on $\bar\mu$. In this case, Hypothesis \ref{H:3.1}(iii)--(v) hold whenever the monotonicity conditions in \cite[Hypothesis 3.1]{ZhangChenFBSDE2024} hold. Indeed, \cite[Hypothesis 3.1]{ZhangChenFBSDE2024}, which concerns FBSDEs without law dependence, consists of Lipschitz conditions as in Hypothesis \ref{H:3.1}(ii), of the pointwise monotonicity conditions \cite[(3.2) and (3.3)]{ZhangChenFBSDE2024} with a constant $c>0$, and of the condition that $\phi(\omega,\cdot)$ is nondecreasing. The last condition implies \eqref{e:3.5} with $\al=0$. Adding \cite[(3.2)]{ZhangChenFBSDE2024} to $\ka^{-1}\Rz$ times \cite[(3.3)]{ZhangChenFBSDE2024} and taking expectations gives \eqref{e:3.3} with $\beta_1=\beta_2=c$. Thus Hypothesis \ref{H:3.1}(v)(a) holds. Hence Corollary \ref{C:main} contains \cite[Theorem 3.6]{ZhangChenFBSDE2024}, with the filtration $\{\wt\sF^a_t\}$ in place of the filtration used in \cite{ZhangChenFBSDE2024}.
\item[\rm (iii)] (The Brownian case.) Suppose that $S_t=t$ for all $t\ge0$, that is, $\nu=0$ and $\ka=1$, and that $a=0$. Then $L_t=t$, $R^a_t=0$ and $B_{L_t}=B_t$. Since $L$ is deterministic, $\wt\sF^a_t=\sG^B_t$ is the natural augmented filtration of $B$, and the martingale representation theorem \cite[Theorem 1.1]{ZhangChenMRT2026} is the classical one. The system \eqref{e:3.1} is the Brownian MF-FBSDE with drift coefficients $b+\de$ and $g+h$ and diffusion coefficient $\si$. Set $A:=(-G^{\mathrm{tr}}(g+h),\,G(b+\de),\,G\si)$ and $U:=(X,Y,Z)$. With the notation of Hypothesis \ref{H:3.1}(iii), $A_i$ denotes $A$ evaluated at $(t,\Theta_i,\PP_{\Theta_i})$ and $U_i:=\Theta_i$, $i=1,2$. Then \eqref{e:3.3} becomes
\[
\EE\bigl[\langle A_1-A_2,U_1-U_2\rangle\bigr]\le-\beta_1\EE[|G\Delta X|^2]-\beta_2\EE\bigl[|G^{\mathrm{tr}}\Delta Y|^2+|G^{\mathrm{tr}}\Delta Z|^2\bigr].
\]
This is the monotonicity inequality in the condition (A1) of \cite{BensoussanYamZhang2015}, with the same matrix $G$ and the same constants $\beta_1$ and $\beta_2$. The inequality \eqref{e:3.5} is the terminal inequality in (A1), in which the constant is denoted by $\al_1$. Besides Lipschitz conditions as in Hypothesis \ref{H:3.1}(ii), the condition (A1) requires that $\beta_1+\beta_2>0$ and $\al_1+\beta_1>0$, and moreover that $\beta_1>0$ and $\al_1>0$ if $n<p$, that $\beta_2>0$ if $n>p$, and that one of these two alternatives holds if $n=p$. Each alternative implies Hypothesis \ref{H:3.1}(v). Hence, in the Brownian case, Hypothesis \ref{H:3.1} is implied by (A1), and Corollary \ref{C:main} contains the existence and uniqueness result \cite[Theorem 2]{BensoussanYamZhang2015}. We point out that Hypothesis \ref{H:3.1}(v)(a) does not require $\al+\beta_1>0$. Hence Hypothesis \ref{H:3.1} is strictly weaker than (A1) in the Brownian case. For example, let $n=p$, $b:=-y$, $\si:=-z$ and $\de=g=h=\phi:=\bzero$. Then Hypothesis \ref{H:3.1} holds with $G=I$, $\beta_1=\al=0$ and $\beta_2=1$. The condition (A1) fails for every matrix $G$ of full rank. Indeed, taking $\Delta Y=\bzero$ and $\Delta Z=\bzero$ in \eqref{e:3.3} shows that $\beta_1=0$, and $\phi=\bzero$ in \eqref{e:3.5} shows that $\al_1=0$, whereas (A1) requires $\al_1+\beta_1>0$.
\end{enumerate}
\end{remark}

\begin{remark}\label{R:3.3}
\begin{enumerate}
\item[\rm (i)] The system \eqref{e:3.1} has the two clocks $dt$ and $dL_{(t-a)^+}$, and the inequality \eqref{e:3.3} accounts for both of them. On the event $\{R^a_t>0\}$, the process $r\mapsto L_{(r-a)^+}$ is constant on $[t,t+R^a_t]$, and only the integrals with respect to $dt$ contribute. On the event $\{R^a_t=0\}$, the integrals with respect to both clocks contribute, and $dL_{(t-a)^+}=\ka^{-1}dt$ by \eqref{e:2.4}. Accordingly, in \eqref{e:3.3} the coefficients $\de$, $\si$ and $h$ are multiplied by $\ka^{-1}\Rz$, which is the density of $dL_{(t-a)^+}$ with respect to $dt$. Thus \eqref{e:3.3} is a monotonicity condition for the combined coefficients $b+\ka^{-1}\Rz\de$, $g+\ka^{-1}\Rz h$ and $\ka^{-1}\Rz\si$, which are obtained by writing the integrals with respect to $dL_{(t-a)^+}$ as integrals with respect to $dt$. The term $\ka^{-1}\EE[|G^{\mathrm{tr}}\Delta Z|^2]$ on the right-hand side contains the same factor $\ka^{-1}$, because $\Delta Z=\Rz\Delta Z$. The inequality \eqref{e:3.3} enters the estimates only in the time-integrated form of Lemma \ref{L:4.5}. It controls $G\Delta X$ if $\beta_1>0$, and it controls $G^{\mathrm{tr}}\Delta Y$ and $G^{\mathrm{tr}}\Delta Z$ if $\beta_2>0$. By \eqref{e:3.0b}, $G^{\mathrm{tr}}\Delta Y$ and $G^{\mathrm{tr}}\Delta Z$ control $\Delta Y$ and $\Delta Z$ if $n\ge p$, and $G\Delta X$ controls $\Delta X$ if $n\le p$. This is the reason for the two alternatives in Hypothesis \ref{H:3.1}(v). The components that are not controlled in this way, namely $\Delta X$ under Hypothesis \ref{H:3.1}(v)(a), and $\Delta Y$ and $\Delta Z$ under Hypothesis \ref{H:3.1}(v)(b), are estimated in Lemma \ref{L:apriori} below.

\item[\rm (ii)] By the It\^o isometry, $\EE\bigl[\bigl|\int_0^T Z_t\dB\bigr|^2\bigr]=\EE\bigl[\int_0^T|Z_t|^2\dL\bigr]$. The values of $Z$ on the random time intervals on which $L_{(t-a)^+}$ is constant influence neither the stochastic integral nor any integral with respect to $dL_{(t-a)^+}$; see \eqref{e:3.2b}. These values do influence integrals of functions of $Z$ with respect to $dt$ and the law $\PP_{(X_t,Y_t,Z_t)}$. Since $b$ and $g$ may depend on $Z$, the values of $Z$ on $\{R^a_t>0\}$ must be fixed. We always take the version with $Z_t=\Rz Z_t$. This normalization is part of the definition \eqref{e:4.1} of the space $\sM_a[0,T]$ below. The normalized $Z$ is an element of $\LL^2_a([0,T];dt)$.
Consequently, $b$ and $g$ are evaluated at this normalized version on both the active and the inactive set. The $X$ and $Y$ components remain unrestricted on the inactive set. For this version, \eqref{e:2.6} gives
\begin{equation}\label{e:3.6}
\EE\Bigl[\int_0^T|Z_t|^2\dL\Bigr]=\ka^{-1}\,\EE\Bigl[\int_0^T|Z_t|^2\,dt\Bigr] .
\end{equation}
This normalization is introduced in \cite[Definition 4.1 and Remark 4.2]{ZhangChenMFControl2026}, where the coefficient of the integral with respect to $dt$ in a mean-field BSDE may depend on $Z$.
\item[\rm (iii)] Bensoussan, Yam and Zhang \cite{BensoussanYamZhang2015} also treat coefficients that depend on the laws only through their first moments, under monotonicity conditions on these moments; see their Assumptions (A2)--(A4). In the present setting, for two solutions $(X^{(i)},Y^{(i)},Z^{(i)})$, $i=1,2$, the integration by parts for the integrals with respect to $dL_{(t-a)^+}$ produces the quantities $\EE[\Rz(Y^{(1)}_t-Y^{(2)}_t)]$ and $\EE[\Rz(X^{(1)}_t-X^{(2)}_t)]$ instead of $\EE[Y^{(1)}_t-Y^{(2)}_t]$ and $\EE[X^{(1)}_t-X^{(2)}_t]$, because $dL_{(t-a)^+}$ is random; see \eqref{e:2.5}. These quantities differ in general, since $Y_t$ and $R^a_t$ are not independent. A direct analogue of (A2)--(A4) therefore requires a different formulation, and we do not pursue it in this paper.
\end{enumerate}
\end{remark}

\begin{remark}\label{R:kappa0}
(The driftless case $\ka=0$.) Throughout this paper $\ka>0$. Suppose instead that $\ka=0$ and that $\nu$ is an infinite measure. We leave out the case in which $\ka=0$ and $\nu$ is a nontrivial finite measure, because it is of a more elementary nature. In that case $S$ is a compound Poisson process, $t\mapsto L_t$ is a step function, and $B_{L_t}$ is a continuous-time random walk that moves only at the renewal times, that is, at the positive values taken by $S$. Almost surely, there are only finitely many renewal times in each bounded time interval. A stochastic differential equation driven by $B_{L_t}$ whose coefficients do not depend on laws then reduces to an ordinary differential equation between two consecutive renewal times, and it can be treated piece by piece.

Under the assumption that $\nu$ is infinite, $S$ is still strictly increasing and $L$ is continuous, and the martingale representation theorem of \cite{ZhangChenMRT2026} still applies. The stochastic maximum principle for sub-diffusions with $\ka\ge0$, without dependence on laws, is established in \cite{ZhangChenGeneralSMP2026}. For the system \eqref{e:3.1}, however, our approach does not extend directly to $\ka=0$, for the following four reasons.
\begin{enumerate}
\item[\rm (i)] (Absence of a density.) The range of a driftless subordinator has Lebesgue measure zero. Hence, almost surely, the measure $dL_{(t-a)^+}$ is singular with respect to $dt$; see \cite[Section 1]{ZhangChenBS2026}. The relations \eqref{e:2.3}--\eqref{e:2.6} have no analogue, and the weight $\ka^{-1}\Rz$ in the monotonicity condition \eqref{e:3.3} is not defined. One has to impose separate monotonicity conditions for the coefficients $b,g$ and for the coefficients $\de,\si,h$, as in \cite{ZhangChenFBSDE2024}.
\item[\rm (ii)] (The process $Z$ in the coefficients $b$, $g$ and in the laws.) A driftless subordinator does not hit points. This is a result of Kesten \cite{Kesten1969}; see \cite[Proposition 1.9]{Bertoin1999}. Hence $\PP(R^a_t=0)=0$ for every $t>a$, and the active set $\{(t,\omega):R^a_t(\omega)=0\}$ is a $dt\otimes d\PP$-null set. The process $Z$ is determined only $dL_{(t-a)^+}\otimes d\PP$-almost everywhere, that is, only on this null set. Hence, for a fixed $t>a$, neither the random variable $Z_t$ nor its law is determined, and the normalization of Remark \ref{R:3.3}(ii) would give $Z=\bzero$, $dt\otimes d\PP$-almost everywhere. Consequently, a dependence of $b$ and $g$ on $Z$, or of any coefficient on the law of $Z_t$, has no meaning.
\item[\rm (iii)] (Laws in the coefficients $\de$, $\si$ and $h$.) For a deterministic function $f\ge0$, the expectation of $\int_0^Tf(t)\dL$ equals $\int_0^Tf(t)\,d\EE[L_{(t-a)^+}]$. Hence the Lipschitz bound \eqref{e:4.8} for $\de,\si,h$ produces the term $\int_0^T\EE[|\Delta X_t|^2]\,d\EE[L_{(t-a)^+}]$. This term comes from the Wasserstein distance of the laws. If $\ka>0$, then $d\EE[L_{(t-a)^+}]\le\ka^{-1}dt$ by \eqref{e:2.3}, and this term is controlled by $\int_0^T\EE[|\Delta X_t|^2]dt$. If $\ka=0$, the measure $d\EE[L_{(t-a)^+}]$ need not have a bounded density with respect to $dt$. For example, let $S$ be the $\beta$-stable subordinator with $0<\beta<1$ and $\EE[e^{-rS_t}]=e^{-tr^\beta}$ for $r,t\ge0$. Then $\EE[L_t]=t^\beta/\Gamma(1+\beta)$, where $\Gamma$ is the Gamma function. The term is then in general not bounded by the two quantities that a monotonicity condition can control, namely $\int_0^T\EE[|\Delta X_t|^2]dt$ and $\EE\bigl[\int_0^T|\Delta X_t|^2\dL\bigr]$.
\item[\rm (iv)] (Unboundedness of $L_{(T-a)^+}$.) If $\ka>0$, then $L_{(T-a)^+}\le T\ka^{-1}$. This bound is used in \eqref{e:4.8b}, in Lemma \ref{L:apriori} and in the supremum estimate of Theorem \ref{T:stab}. If $\ka=0$, the random variable $L_{(T-a)^+}$ is not bounded, and these estimates have to be replaced by estimates with random weights. This is possible when there is no dependence on laws, because $L_{(T-a)^+}$ is $\wt\sF^a_0$-measurable and has finite exponential moments. Such weighted estimates are proved in \cite[Lemma 2.6]{ZhangChenGeneralSMP2026} for forward equations and in \cite[Theorem 3.4]{ZhangChenGeneralSMP2026} for BSDEs.
\end{enumerate}
Items (ii) and (iii) concern the two main features of the present paper, namely the dependence of $b$ and $g$ on $Z$ and the dependence of all coefficients on the law of $(X,Y,Z)$. The term in (iii) does not appear if $\de,\si,h$ depend on the conditional law of the solution given $\sG^L_{T-a}$ instead of its law, because $L$ is $\sG^L_{T-a}$-measurable. We expect that a well-posedness theory for $\ka=0$ can be developed for such coefficients, with $b$ and $g$ independent of $Z$, under separate monotonicity conditions for the two clocks. This requires different hypotheses and a different solution space, and we do not pursue it in this paper.
\end{remark}

\begin{remark}\label{R:weak}
(Sufficient conditions and examples.)
\begin{enumerate}
\item[\rm (i)] (Conditions on the two events.) Suppose that there are constants $\ga_1,\ga_2>0$ such that, for every $t\in[0,T)$ and all $\Theta_1,\Theta_2$ as in Hypothesis \ref{H:3.1}(iii),
\begin{align}
&\EE\bigl[\1_{\{R^a_t>0\}}\bigl\{\langle \Delta b,G^{\mathrm{tr}}\Delta Y\rangle-\langle\Delta g,G\Delta X\rangle\bigr\}\bigr]\nonumber\\
&\qquad\le-\ga_1\,\EE\bigl[\1_{\{R^a_t>0\}}\bigl\{|G\Delta X|^2+|G^{\mathrm{tr}}\Delta Y|^2\bigr\}\bigr],\label{e:3.ev1}\\
&\EE\Bigl[\Rz\bigl\{\ka^{-1}\langle \Delta\si,G^{\mathrm{tr}}\Delta Z\rangle+\langle\Delta b+\ka^{-1}\Delta\de,G^{\mathrm{tr}}\Delta Y\rangle-\langle\Delta g+\ka^{-1}\Delta h,G\Delta X\rangle\bigr\}\Bigr]\nonumber\\
&\qquad\le-\ga_2\,\EE\bigl[\Rz\bigl\{\ka^{-1}|G^{\mathrm{tr}}\Delta Z|^2+|G\Delta X|^2+|G^{\mathrm{tr}}\Delta Y|^2\bigr\}\bigr].\label{e:3.ev2}
\end{align}
The condition \eqref{e:3.ev1} concerns the inactive set, where only the integrals with respect to $dt$ contribute, and \eqref{e:3.ev2} concerns the active set, where the integrals with respect to both clocks contribute. Since $\Delta Z=\Rz\Delta Z$, adding \eqref{e:3.ev1} and \eqref{e:3.ev2} gives \eqref{e:3.3} with $\beta_1=\beta_2=\ga_1\wedge\ga_2$. The conditions \eqref{e:3.ev1} and \eqref{e:3.ev2} are natural when the coefficients do not depend on laws, because they then follow from pointwise inequalities. When $b$ or $g$ depends on the law of $(X,Y)$, the condition \eqref{e:3.ev1} is restrictive. Its left-hand side involves the laws of $\Theta_1$ and $\Theta_2$, which depend on the values of $\Theta_1$ and $\Theta_2$ on the whole of $\Omega$, while its right-hand side involves $\Delta X$ and $\Delta Y$ only on $\{R^a_t>0\}$. For example, let $n=p=1$, $G=1$, $g(t,x,y,z,\mu):=x$ and $b(t,x,y,z,\mu):=-y+\varepsilon\int x'\,\mu(dx',dy',dz')$ with $\varepsilon>0$, and let $t$ be such that $0<\PP(R^a_t=0)<1$; if $\nu\ne0$, every $t\in(a,T)$ has this property, by \cite[(3.4) and (3.5)]{ZhangChenSMP2024} and by the positivity of $\PP(R^a_t>0)$ stated after \eqref{e:2.2}. Take $\Delta X=c\,\Rz$ with a constant $c>0$, $\Delta Y=\1_{\{R^a_t>0\}}$ and $\Delta Z=0$. Then the left-hand side of \eqref{e:3.ev1} is $\PP(R^a_t>0)\bigl(\varepsilon c\,\PP(R^a_t=0)-1\bigr)$, and its right-hand side is $-\ga_1\PP(R^a_t>0)$. Hence \eqref{e:3.ev1} fails for large $c$, for every $\ga_1>0$. In contrast, \eqref{e:3.3} involves only expectations over the whole of $\Omega$, and it holds in this example if $\varepsilon$ is small and $\de,\si,h$ are as in (ii) below. This is the reason why Hypothesis \ref{H:3.1}(iii) is stated with expectations over the whole of $\Omega$.
\item[\rm (ii)] (An example with coefficients that depend on laws.) Let $n=p$ and $G=I$. Let $\rho_b,\rho_g,\rho_\de,\rho_\si,\rho_h$ and $\rho_\phi$ be coefficients of the same type as $b,g,\de,\si,h$ and $\phi$ that satisfy Hypothesis \ref{H:3.1}(i) and (ii) with $K=1$. They may depend on the law of $(X,Y,Z)$ in any way that is Lipschitz continuous with respect to $\cW_2$. For $\varepsilon>0$ with $9(\ka\vee\ka^{-1})\varepsilon<1$, define
\begin{align*}
b&:=-y+\varepsilon\rho_b,&\de&:=-y+\varepsilon\rho_\de,&\si&:=-z+\varepsilon\rho_\si,\\
g&:=x+\varepsilon\rho_g,&h&:=x+\varepsilon\rho_h,&\phi&:=x+\varepsilon\rho_\phi .
\end{align*}
Then Hypothesis \ref{H:3.1}(i) and (ii) hold with $K=1+\varepsilon$, \eqref{e:3.3} holds with $\beta_1=\beta_2=1-9(\ka\vee\ka^{-1})\varepsilon$, and \eqref{e:3.5} holds with $\al=1-2\varepsilon$. To see this, let $N^2:=\EE[|\Delta X|^2+|\Delta Y|^2+|\Delta Z|^2]$. By Hypothesis \ref{H:3.1}(ii) for $\rho_\psi$ and by \eqref{e:3.2}, $\EE[|\Delta\rho_\psi|^2]\le8N^2$ for $\psi=b,g,\de,\si,h$. By the Cauchy--Schwarz inequality, the terms with $\varepsilon$ on the left-hand side of \eqref{e:3.3} are at most $\varepsilon(4+5\ka^{-1})N^2$. The other terms on the left-hand side are at most $-\EE[|\Delta X|^2+|\Delta Y|^2]-\ka^{-1}\EE[|\Delta Z|^2]$. Since $N^2\le(1\vee\ka)\bigl(\EE[|\Delta X|^2+|\Delta Y|^2]+\ka^{-1}\EE[|\Delta Z|^2]\bigr)$ and $(4+5\ka^{-1})(1\vee\ka)\le9(\ka\vee\ka^{-1})$, \eqref{e:3.3} follows. Similarly, $\EE[|\Delta\rho_\phi|^2]\le4\,\EE[|\Delta X_T|^2]$ gives \eqref{e:3.5}. Thus Hypothesis \ref{H:3.1} holds, and both alternatives (a) and (b) of Hypothesis \ref{H:3.1}(v) are satisfied.
\item[\rm (iii)] (An example with degenerate monotonicity.) Let $n=p$ and $G=I$. Let $A$, $Q$, $M$ and $C^1,\dots,C^d$ be bounded $\{\wt\sF^a_t\}$-progressively measurable processes with values in $\R^{n\times n}$, let $D\in\LL^2_a([0,T];dL;\R^{n\times d})$, and let $H$ be a bounded $\wt\sF^a_T$-measurable random matrix in $\R^{n\times n}$. Suppose that there is a constant $q>0$ such that, almost surely, $\langle M_tx,x\rangle\ge0$, $\langle Q_tx,x\rangle\ge q|x|^2$ and $\langle Hx,x\rangle\ge q|x|^2$ for all $t\in[0,T]$ and $x\in\R^n$. For $z\in\R^{n\times d}$ with columns $z^1,\dots,z^d$, define
\begin{gather*}
b:=A_tx-M_ty,\qquad\de:=\bzero,\qquad\si:=(C^1_tx,\dots,C^d_tx)+D_t,\\
g:=A_t^{\mathrm{tr}}y+Q_tx,\qquad h:=\sum_{j=1}^d(C^j_t)^{\mathrm{tr}}z^j,\qquad\phi:=Hx .
\end{gather*}
In \eqref{e:3.3}, the terms with $A$ cancel, and $\langle\Delta\si,\Delta Z\rangle=\sum_{j=1}^d\langle C^j\Delta X,\Delta Z^j\rangle=\langle\Delta h,\Delta X\rangle$. Hence the left-hand side of \eqref{e:3.3} equals $-\EE[\langle M\Delta Y,\Delta Y\rangle]-\EE[\langle Q\Delta X,\Delta X\rangle]\le-q\,\EE[|\Delta X|^2]$. Thus \eqref{e:3.3} holds with $\beta_1=q$ and $\beta_2=0$, \eqref{e:3.5} holds with $\al=q$, and Hypothesis \ref{H:3.1}(v)(b) holds. In this example, $\si$ does not depend on $z$, and the condition \eqref{e:3.3} gives no bound on $\Delta Z$, and no bound on $\Delta Y$ if $M=0$. In particular, \eqref{e:3.ev2} fails. Systems of this form have the structure of the Hamiltonian systems of linear-quadratic stochastic control problems, in which $M=\mathsf B\mathsf R^{-1}\mathsf B^{\mathrm{tr}}$ for a control matrix $\mathsf B$ and a control weight $\mathsf R$.
\end{enumerate}
\end{remark}

\begin{remark}\label{R:lq}
(Comparison with \cite{ChenFengZhang2026}.) In the linear-quadratic mean-field game driven by sub-diffusions studied in \cite{ChenFengZhang2026}, the decentralized strategies of the agents are determined by the consistency condition system \cite[(3.4)]{ChenFengZhang2026}. This system is linear, with $n=p$ and $d=1$. Its coefficients depend on the laws only through $\EE[X_t]$ and $\EE[X_T]$, the forward equation contains no integral with respect to $dL_{(t-a)^+}$, and $\si$ does not depend on $Z$. Up to the signs of $Y$ and $Z$, its structure is similar to that of the example in Remark \ref{R:weak}(iii). However, the drift of its forward equation depends on $Y_t$ through the conditional expectation $\EE[Y_t\,|\,\sF^{a,\prime}_t]$, where $\{\sF^{a,\prime}_t\}$ is the natural augmented filtration of the sub-diffusion. Because of this conditional expectation, the system \cite[(3.4)]{ChenFengZhang2026} is not of the form \eqref{e:3.1}, and the results of the present paper do not apply to it directly. Its well-posedness is proved in \cite[Theorem 4.1]{ChenFengZhang2026} by the discounting method, which uses the linearity of the system. That proof requires a dissipativity condition and a smallness condition on the product of the forward and backward coupling strengths. In contrast, the present paper develops a general well-posedness theory for \eqref{e:3.1}. We consider nonlinear random coefficients that may depend on $Z$ and on the law of $(X,Y,Z)$, in arbitrary dimensions, under the monotonicity condition of Hypothesis \ref{H:3.1} and without any smallness condition. We also prove the stability of the solution.
\end{remark}

\begin{remark}\label{R:dh}
(Comparison with \cite{DiNunnoHaferkorn2017}.) Di Nunno and Haferkorn \cite{DiNunnoHaferkorn2017} consider a Brownian noise with the time change $\int_0^t\lambda_s\,ds$, together with a time-changed Poisson random measure. The rate $\lambda\ge0$ is an integrable process that is independent of the Brownian motion and continuous in probability; see \cite[Section 2]{DiNunnoHaferkorn2017}. By \eqref{e:2.4}, the time change $L_{(t-a)^+}$ of the present paper is of this form, with the rate $\lambda_t=\ka^{-1}\Rz$. If $a=0$, this rate is continuous in probability. Indeed, by \cite[(3.5)]{ZhangChenSMP2024} and the regenerative property of the range of $S$, $\PP(R^0_t=0)=\ka\vartheta(t)$ and $\PP(R^0_t=0,\,R^0_s=0)=\ka^2\vartheta(t)\vartheta(s-t)$ for $0\le t<s$, where $\vartheta$ is the continuous density of the potential measure $A\mapsto\EE\bigl[\int_0^\infty\1_{\{S_r\in A\}}\,dr\bigr]$ of $S$ and $\vartheta(0)=\ka^{-1}$; see \cite[(3.4)]{ZhangChenSMP2024}. Hence $\lim_{s\to t}\PP(\1_{\{R^0_s=0\}}\ne\1_{\{R^0_t=0\}})=0$. If $a>0$, the rate jumps from $0$ to $\ka^{-1}$ at the time $a$.

The two settings have the following features in common.
\begin{enumerate}
\item[\rm (i)] In \cite{DiNunnoHaferkorn2017}, the backward equations are solved in a filtration that contains the whole information on the time change at time $0$, and the initial term of the martingale representation is the conditional expectation given the $\si$-field generated by the time change; see \cite[(2.4) and Section 2]{DiNunnoHaferkorn2017}. The filtration $\{\wt\sF^a_t\}$ and \cite[Theorem 1.1]{ZhangChenMRT2026} have the same structure; see \eqref{e:2.1b}.
\item[\rm (ii)] In the mean-field BSDE \cite[(4.2)]{DiNunnoHaferkorn2017}, the coefficient of the integral with respect to $dt$ is called the generator. Its Lipschitz condition in the variable $z$ is weighted by the rate $\lambda_t$; see \cite[Assumptions 2, (C3)]{DiNunnoHaferkorn2017}. Thus the generator does not depend on $z$ at the times at which the rate vanishes. This corresponds to the normalization $Z_t=\Rz Z_t$ of Remark \ref{R:3.3}(ii).
\end{enumerate}
The two settings differ as follows. In \cite{DiNunnoHaferkorn2017}, the mean-field stochastic differential equation and the mean-field BSDE are solved separately, under Lipschitz conditions; see \cite[Theorems 3.4 and 4.1]{DiNunnoHaferkorn2017}. The forward and the backward equation are not coupled, the equations contain no drift terms with respect to the time change, which correspond to $\de$ and $h$ in \eqref{e:3.1}, and the BSDE depends on laws through an independent copy of the solution. The present paper treats fully coupled systems that contain integrals with respect to $dL_{(t-a)^+}$ and that have general dependence on laws, under the monotonicity condition of Hypothesis \ref{H:3.1}. On the other hand, \cite{DiNunnoHaferkorn2017} covers general rates $\lambda$ and noises with jumps, which are not considered here.
\end{remark}

\section{Existence and uniqueness}\label{S4}

\subsection{The solution space}

Let $0\le a<T<\infty$. For triples $\Theta=(X,Y,Z)$ of processes with values in $\R^n\times\R^p\times\R^{p\times d}$, define
\begin{equation}\label{e:4.1}
\begin{aligned}
\sM_a[0,T]:=\Bigl\{\Theta=(X,Y,Z):\ &\Theta\text{ is }\{\wt\sF^a_t\}_{t\in[0,T]}\text{-progressively measurable},\\
&Z_t=\Rz Z_t\ \text{for almost every } t\in[0,T] \text{ almost surely, and}\\
&\EE\Bigl[|X_T|^2+\int_0^T\bigl(|X_t|^2+|Y_t|^2\bigr)dt+\int_0^T|Z_t|^2\dL\Bigr]<\infty\Bigr\},
\end{aligned}
\end{equation}
and
\begin{equation}\label{e:4.2}
\|\Theta\|_{\sM_a[0,T]}:=\Bigl(\EE\Bigl[|X_T|^2+\int_0^T\bigl(|X_t|^2+|Y_t|^2\bigr)dt+\int_0^T|Z_t|^2\dL\Bigr]\Bigr)^{1/2}.
\end{equation}
Two elements $(X,Y,Z)$ and $(X',Y',Z')$ of $\sM_a[0,T]$ are identified if $X=X'$ and $Y=Y'$ $dt\otimes d\PP$-almost everywhere, $X_T=X'_T$ almost surely, and $Z=Z'$ $dt\otimes d\PP$-almost everywhere. By \eqref{e:3.6}, the last requirement is equivalent to $Z=Z'$ $dL_{(t-a)^+}\otimes d\PP$-almost everywhere.

\begin{lemma}\label{L:4.1}
The space $\sM_a[0,T]$ with the norm \eqref{e:4.2} is a Banach space.
\end{lemma}

\begin{proof}
The map $(X,Y,Z)\mapsto((X_t)_{t<T},X_T,Y,Z)$ identifies $\sM_a[0,T]$ with the product of $L^2(\Omega\times[0,T],dt\otimes d\PP;\R^n)$, $L^2(\Omega,\wt\sF^a_T,\PP;\R^n)$, $L^2(\Omega\times[0,T],dt\otimes d\PP;\R^p)$ and the closed subspace $\{Z:\ Z=\Rz Z\}$ of $L^2(\Omega\times[0,T],dt\otimes d\PP;\R^{p\times d})$, where in the first, third and fourth factors only progressively measurable processes are admitted. The map is onto, because for $U$ progressively measurable and $\eta$ $\wt\sF^a_T$-measurable, the process $X_t:=U_t\1_{\{t<T\}}+\eta\1_{\{t=T\}}$ is progressively measurable. Progressively measurable processes form a closed subspace of $L^2(dt\otimes d\PP)$. By \eqref{e:3.6}, the norm \eqref{e:4.2} is the product norm up to the factor $\ka^{-1/2}$ in the last component. Hence $\sM_a[0,T]$ is complete.
\end{proof}

\begin{definition}\label{D:4.2}
Let $0\le a<T<\infty$, let $\xi\in L^2(\Omega,\wt\sF^a_0,\PP;\R^n)$, and let the coefficients $b,\de,\si,g,h,\phi$ be as in Section \ref{S3}.
\begin{enumerate}
\item[\rm (i)] A triple $\Theta=(X,Y,Z)$ is called an \emph{$L^2$ adapted solution} of the MF-FBSDE \eqref{e:3.1} if $\Theta\in\sM_a[0,T]$, if $X$ and $Y$ have continuous paths, and if, for every $t\in[0,T]$, almost surely,
\begin{equation}\label{e:4.3}
\left\{
\begin{aligned}
X_t&=\xi+\int_0^t b(s,\Theta_s,\PP_{\Theta_s})\,ds+\int_0^t\de(s,\Theta_s,\PP_{\Theta_s})\dLs\\
&\quad+\int_0^t\si(s,\Theta_s,\PP_{\Theta_s})\dBs,\\
Y_t&=\phi(X_T,\PP_{X_T})+\int_t^T g(s,\Theta_s,\PP_{\Theta_s})\,ds+\int_t^T h(s,\Theta_s,\PP_{\Theta_s})\dLs\\
&\quad-\int_t^T Z_s\dBs .
\end{aligned}
\right.
\end{equation}
Here $\PP_{\Theta_s}$ is the law of $\Theta_s=(X_s,Y_s,Z_s)$, and $\PP_{X_T}$ is the law of $X_T$. The integrals with respect to $ds$ and $dL_{(s-a)^+}$ are pathwise Lebesgue--Stieltjes integrals, and the integrals with respect to $dB_{L_{(s-a)^+}}$ are It\^o integrals with respect to the continuous square integrable $\{\wt\sF^a_t\}$-martingale $B_{L_{(t-a)^+}}$. All integrals are well defined for $\Theta\in\sM_a[0,T]$ by Lemma \ref{L:4.4}(i).
\item[\rm (ii)] The $L^2$ adapted solution of \eqref{e:3.1} is called \emph{unique} if any two $L^2$ adapted solutions $(X,Y,Z)$ and $(\wt X,\wt Y,\wt Z)$ satisfy
\[
\PP\bigl(X_t=\wt X_t\text{ and }Y_t=\wt Y_t\text{ for all }t\in[0,T]\bigr)=1\qquad\text{and}\qquad\EE\Bigl[\int_0^T|Z_t-\wt Z_t|^2\dL\Bigr]=0 .
\]
\end{enumerate}
By \eqref{e:3.6}, the last identity is equivalent to $Z=\wt Z$ $dt\otimes d\PP$-almost everywhere. The requirement $Z_t=\Rz Z_t$ in the definition \eqref{e:4.1} of $\sM_a[0,T]$ is the normalization of Remark \ref{R:3.3}(ii). It makes the law $\PP_{\Theta_s}$ and the integrals with respect to $ds$ in \eqref{e:4.3} well defined, since $b$ and $g$ may depend on $Z$.
\end{definition}

\subsection{The continuation family}

Let $\xi\in L^2(\Omega,\wt\sF^a_0,\PP;\R^n)$, and let $G\in\R^{p\times n}$ be a matrix of full rank. When Hypothesis \ref{H:3.1} is assumed, $G$ is the matrix in Hypothesis \ref{H:3.1}(iii). For $\la\in[0,1]$ we consider the system
\begin{equation}\label{e:4.4}
\left\{
\begin{aligned}
dX_t&=\bigl[-(1-\la)G^+Y_t+\la\,b(t,X_t,Y_t,Z_t,\PP_{(X_t,Y_t,Z_t)})+b^0_t\bigr]dt\\
&\quad+\bigl[-(1-\la)G^+Y_t+\la\,\de(t,X_t,Y_t,Z_t,\PP_{(X_t,Y_t,Z_t)})+\de^0_t\bigr]\dL\\
&\quad+\bigl[-(1-\la)G^+Z_t+\la\,\si(t,X_t,Y_t,Z_t,\PP_{(X_t,Y_t,Z_t)})+\si^0_t\bigr]\dB,\\
-dY_t&=\bigl[(1-\la)GX_t+\la\,g(t,X_t,Y_t,Z_t,\PP_{(X_t,Y_t,Z_t)})+g^0_t\bigr]dt\\
&\quad+\bigl[(1-\la)GX_t+\la\,h(t,X_t,Y_t,Z_t,\PP_{(X_t,Y_t,Z_t)})+h^0_t\bigr]\dL-Z_t\dB,\\
X_0&=\xi,\qquad Y_T=\la\,\phi(X_T,\PP_{X_T})+(1-\la)GX_T+\phi^0 .
\end{aligned}
\right.
\end{equation}
The inhomogeneous terms are given processes and random variables with
\begin{equation}\label{e:4.5}
\begin{gathered}
b^0\in\LL^2_a([0,T];dt;\R^n),\quad g^0\in\LL^2_a([0,T];dt;\R^p),\quad
\de^0\in\LL^2_a([0,T];dL;\R^n),\\
h^0\in\LL^2_a([0,T];dL;\R^p),\quad
\si^0\in\LL^2_a([0,T];dL;\R^{n\times d}),\quad
\phi^0\in L^2(\Omega,\wt\sF^a_T,\PP;\R^p).
\end{gathered}
\end{equation}
A solution of \eqref{e:4.4} is understood in the sense of Definition \ref{D:4.2}, with the coefficients of \eqref{e:4.4} in place of those of \eqref{e:3.1}. For $\la=1$ and vanishing inhomogeneous terms, \eqref{e:4.4} is \eqref{e:3.1}. For $\la<1$, the terms with $G^+$ and $G$ are chosen such that the system for $\la=0$ can be solved explicitly (Lemma \ref{L:4.6}), and such that the monotonicity estimate \eqref{e:4.24} in the proof of Lemma \ref{L:step} holds uniformly in $\la$.

\begin{lemma}\label{L:4.3}
Let $(b,\de,\si,g,h,\phi)$ satisfy Hypothesis \ref{H:3.1}(i) and (ii) with Lipschitz constant $K$, and let the inhomogeneous terms satisfy \eqref{e:4.5}. For every $\la\in[0,1]$, the coefficients
\begin{align*}
b^\la(t,x,y,z,\mu)&:=-(1-\la)G^+y+\la b(t,x,y,z,\mu)+b^0_t,\\
g^\la(t,x,y,z,\mu)&:=(1-\la)Gx+\la g(t,x,y,z,\mu)+g^0_t,\\
\de^\la(t,x,y,z,\mu)&:=-(1-\la)G^+y+\la\de(t,x,y,z,\mu)+\de^0_t,\\
h^\la(t,x,y,z,\mu)&:=(1-\la)Gx+\la h(t,x,y,z,\mu)+h^0_t,\\
\si^\la(t,x,y,z,\mu)&:=-(1-\la)G^+z+\la\si(t,x,y,z,\mu)+\si^0_t,\\
\phi^\la(x,\bar\mu)&:=\la\phi(x,\bar\mu)+(1-\la)Gx+\phi^0
\end{align*}
of \eqref{e:4.4} satisfy Hypothesis \ref{H:3.1}(i) and (ii) with Lipschitz constant $K+|G|+|G^+|$.
\end{lemma}

\begin{proof}
Fix $\la\in[0,1]$. Hypothesis \ref{H:3.1}(i) for $(b^\la,\de^\la,\si^\la,g^\la,h^\la,\phi^\la)$ follows from Hypothesis \ref{H:3.1}(i) for $(b,\de,\si,g,h,\phi)$ and from \eqref{e:4.5}, because, for example, $b^\la(t,\bzero,\bzero,\bzero,\mu_{\bzero})=\la\,b(t,\bzero,\bzero,\bzero,\mu_{\bzero})+b^0_t$. Hypothesis \ref{H:3.1}(ii) follows from Hypothesis \ref{H:3.1}(ii) for $(b,\de,\si,g,h,\phi)$, from $\la\le1$, and from the fact that the maps $y\mapsto G^+y$, $z\mapsto G^+z$ and $x\mapsto Gx$ are Lipschitz with constants $|G^+|$, $|G^+|$ and $|G|$.
\end{proof}

\begin{lemma}\label{L:4.4}
Let $(b,\de,\si,g,h,\phi)$ be coefficients as in Section \ref{S3} that satisfy Hypothesis \ref{H:3.1}(i) and (ii) with Lipschitz constant $K$. Let $\Theta=(X,Y,Z)$ and $\wt\Theta=(\wt X,\wt Y,\wt Z)$ belong to $\sM_a[0,T]$, and write $\Delta X:=X-\wt X$, $\Delta Y:=Y-\wt Y$ and $\Delta Z:=Z-\wt Z$.
\begin{enumerate}
\item[\rm (i)] We have
\begin{gather*}
b(\cdot,\Theta,\PP_\Theta)\in\LL^2_a([0,T];dt;\R^n),\qquad g(\cdot,\Theta,\PP_\Theta)\in\LL^2_a([0,T];dt;\R^p),\\
\de(\cdot,\Theta,\PP_\Theta)\in\LL^2_a([0,T];dL;\R^n),\qquad h(\cdot,\Theta,\PP_\Theta)\in\LL^2_a([0,T];dL;\R^p),\\
\si(\cdot,\Theta,\PP_\Theta)\in\LL^2_a([0,T];dL;\R^{n\times d}),\qquad
\phi(X_T,\PP_{X_T})\in L^2(\Omega,\wt\sF^a_T,\PP;\R^p).
\end{gather*}
\item[\rm (ii)] Set $\Delta b_t:=b(t,\Theta_t,\PP_{\Theta_t})-b(t,\wt\Theta_t,\PP_{\wt\Theta_t})$, and define $\Delta\psi_t$ for $\psi=g,\de,\si,h$ in the same way. Let $\Delta\phi:=\phi(X_T,\PP_{X_T})-\phi(\wt X_T,\PP_{\wt X_T})$, and set
\[
\Lambda_{r,t}(\Delta\Theta):=\int_r^t\EE\bigl[|\Delta X_s|^2+|\Delta Y_s|^2\bigr]ds+\EE\Bigl[\int_r^t|\Delta Z_s|^2\dLs\Bigr],\qquad0\le r\le t\le T.
\]
Then
\begin{equation}\label{e:4.7}
\EE\bigl[|\Delta\phi|^2\bigr]\le4K^2\,\EE\bigl[|\Delta X_T|^2\bigr],
\end{equation}
and for all $0\le r\le t\le T$,
\begin{align}
\EE\Bigl[\int_r^t|\Delta\psi_s|^2\,ds\Bigr]&\le8K^2(\ka\vee\ka^{-1})\,\Lambda_{r,t}(\Delta\Theta)\qquad\text{for }\psi=b,g,\label{e:4.6}\\
\EE\Bigl[\int_r^t|\Delta\psi_s|^2\dLs\Bigr]&\le8K^2(\ka\vee\ka^{-1})\,\Lambda_{r,t}(\Delta\Theta)\qquad\text{for }\psi=\de,\si,h .\label{e:4.8}
\end{align}
\end{enumerate}
\end{lemma}

\begin{proof}
Let $\Theta,\wt\Theta\in\sM_a[0,T]$. We first prove (ii). Let $\psi\in\{b,g,\de,\si,h\}$. By Hypothesis \ref{H:3.1}(ii) and \eqref{e:3.2}, for almost every $s$,
\[
|\Delta\psi_s|^2\le4K^2\bigl(|\Delta X_s|^2+|\Delta Y_s|^2+|\Delta Z_s|^2+\cW_2^2(\PP_{\Theta_s},\PP_{\wt\Theta_s})\bigr)
\le4K^2\bigl(w_s+\EE[w_s]\bigr),
\]
where $w_s:=|\Delta X_s|^2+|\Delta Y_s|^2+|\Delta Z_s|^2$. Similarly, $|\Delta\phi|^2\le2K^2\bigl(|\Delta X_T|^2+\cW_2^2(\PP_{X_T},\PP_{\wt X_T})\bigr)\le2K^2\bigl(|\Delta X_T|^2+\EE[|\Delta X_T|^2]\bigr)$, which gives \eqref{e:4.7}. Since $\Delta Z_s=\1_{\{R^a_s=0\}}\Delta Z_s$, we have $\int_r^t\EE[|\Delta Z_s|^2]ds=\ka\,\EE\bigl[\int_r^t|\Delta Z_s|^2\dLs\bigr]$ by \eqref{e:2.6}. For $\psi=b,g$, we integrate in $s$ over $[r,t]$ and take expectations:
\begin{align*}
\EE\Bigl[\int_r^t|\Delta\psi_s|^2ds\Bigr]&\le8K^2\Bigl(\int_r^t\EE\bigl[|\Delta X_s|^2+|\Delta Y_s|^2\bigr]ds+\ka\,\EE\Bigl[\int_r^t|\Delta Z_s|^2\dLs\Bigr]\Bigr)\\
&\le8K^2(\ka\vee\ka^{-1})\,\Lambda_{r,t}(\Delta\Theta).
\end{align*}
For $\psi=\de,\si,h$, we integrate against $dL_{(s-a)^+}$ over $[r,t]$ and take expectations. By \eqref{e:2.5}, $\EE\bigl[\int_r^t(|\Delta X_s|^2+|\Delta Y_s|^2)\dLs\bigr]\le\ka^{-1}\int_r^t\EE[|\Delta X_s|^2+|\Delta Y_s|^2]ds$. By \eqref{e:2.5} for the deterministic function $s\mapsto\EE[w_s]$, $\EE\bigl[\int_r^t\EE[w_s]\dLs\bigr]\le\ka^{-1}\int_r^t\EE[w_s]\,ds=\ka^{-1}\int_r^t\EE[|\Delta X_s|^2+|\Delta Y_s|^2]ds+\EE\bigl[\int_r^t|\Delta Z_s|^2\dLs\bigr]$. Therefore
\begin{align*}
\EE\Bigl[\int_r^t|\Delta\psi_s|^2\dLs\Bigr]&\le8K^2\Bigl(\ka^{-1}\int_r^t\EE\bigl[|\Delta X_s|^2+|\Delta Y_s|^2\bigr]ds+\EE\Bigl[\int_r^t|\Delta Z_s|^2\dLs\Bigr]\Bigr)\\
&\le8K^2(\ka\vee\ka^{-1})\,\Lambda_{r,t}(\Delta\Theta).
\end{align*}

For (i) we apply the same computation with $\wt\Theta$ replaced by the triple $(\bzero,\bzero,\bzero)$, whose law at each time is $\mu_{\bzero}$. For instance, with $w_s:=|X_s|^2+|Y_s|^2+|Z_s|^2$,
\[
|b(s,\Theta_s,\PP_{\Theta_s})|^2\le2\,|b(s,\bzero,\bzero,\bzero,\mu_{\bzero})|^2+8K^2\,(w_s+\EE[w_s]).
\]
We integrate, take expectations and use Hypothesis \ref{H:3.1}(i).
The coefficients $\de,\si,h$ and $\phi$ are treated in the same way, using \eqref{e:2.5} and \eqref{e:3.6}.
Progressive measurability was discussed in Remark \ref{R:3.2}(i).
\end{proof}

\begin{lemma}\label{L:4.5}
Suppose that Hypothesis \ref{H:3.1} holds. Let $\Theta,\wt\Theta\in\sM_a[0,T]$, use the notation of Lemma \ref{L:4.4}, and set
\begin{align*}
\sC_X(\Delta\Theta)&:=\int_0^T\EE\bigl[|G\Delta X_t|^2\bigr]dt,\\
\sC_{YZ}(\Delta\Theta)&:=\int_0^T\EE\bigl[|G^{\mathrm{tr}}\Delta Y_t|^2\bigr]dt+\EE\Bigl[\int_0^T|G^{\mathrm{tr}}\Delta Z_t|^2\dL\Bigr].
\end{align*}
Then
\begin{align*}
&\EE\Bigl[\int_0^T\bigl(\langle \Delta b_t,G^{\mathrm{tr}}\Delta Y_t\rangle-\langle\Delta g_t,G\Delta X_t\rangle\bigr)dt\Bigr]\\
&\quad+\EE\Bigl[\int_0^T\bigl(\langle \Delta\de_t,G^{\mathrm{tr}}\Delta Y_t\rangle+\langle \Delta\si_t,G^{\mathrm{tr}}\Delta Z_t\rangle-\langle\Delta h_t,G\Delta X_t\rangle\bigr)\dL\Bigr]\\
&\le-\beta_1\,\sC_X(\Delta\Theta)-\beta_2\,\sC_{YZ}(\Delta\Theta).
\end{align*}
\end{lemma}

\begin{proof}
Let Hypothesis \ref{H:3.1} hold and let $\Theta,\wt\Theta\in\sM_a[0,T]$. Set $F_t:=\langle \Delta b_t,G^{\mathrm{tr}}\Delta Y_t\rangle-\langle\Delta g_t,G\Delta X_t\rangle$ and $H_t:=\langle \Delta\de_t,G^{\mathrm{tr}}\Delta Y_t\rangle+\langle \Delta\si_t,G^{\mathrm{tr}}\Delta Z_t\rangle-\langle\Delta h_t,G\Delta X_t\rangle$. By Lemma \ref{L:4.4}(i) and the Cauchy--Schwarz inequality, $\EE\bigl[\int_0^T|F_t|\,dt\bigr]<\infty$ and $\EE\bigl[\int_0^T|H_t|\dL\bigr]<\infty$. By the real-valued form of \eqref{e:2.5},
\[
\EE\Bigl[\int_0^TH_t\dL\Bigr]=\ka^{-1}\int_0^T\EE\bigl[\Rz H_t\bigr]dt .
\]
Therefore the left-hand side of the claimed inequality equals
\[
\int_0^T\Bigl(\EE\bigl[F_t\bigr]+\ka^{-1}\,\EE\bigl[\Rz H_t\bigr]\Bigr)dt .
\]
For almost every $t\in[0,T)$, the random variables $X_t,Y_t,Z_t,\wt X_t,\wt Y_t,\wt Z_t$ are square integrable and $\wt\sF^a_t$-measurable, and $Z_t=\Rz Z_t$ and $\wt Z_t=\Rz\wt Z_t$ almost surely. Hence \eqref{e:3.3} applies at almost every fixed $t$ with $(X_1,Y_1,Z_1)=\Theta_t$ and $(X_2,Y_2,Z_2)=\wt\Theta_t$, and the integrand in the last display is the left-hand side of \eqref{e:3.3}. Consequently, the last display is at most
\[
-\beta_1\int_0^T\EE\bigl[|G\Delta X_t|^2\bigr]dt-\beta_2\int_0^T\Bigl(\EE\bigl[|G^{\mathrm{tr}}\Delta Y_t|^2\bigr]+\ka^{-1}\,\EE\bigl[|G^{\mathrm{tr}}\Delta Z_t|^2\bigr]\Bigr)dt .
\]
Since $G^{\mathrm{tr}}\Delta Z_t=\Rz G^{\mathrm{tr}}\Delta Z_t$, \eqref{e:2.6} gives $\ka^{-1}\int_0^T\EE[|G^{\mathrm{tr}}\Delta Z_t|^2]dt=\EE\bigl[\int_0^T|G^{\mathrm{tr}}\Delta Z_t|^2\dL\bigr]$. This proves the claim.
\end{proof}

\begin{lemma}\label{L:4.5b}
Let $(b,\de,\si,g,h,\phi)$ be coefficients as in Section \ref{S3} that satisfy Hypothesis \ref{H:3.1}(i) and (ii) with Lipschitz constant $K$. Let $k\ge1$ be an integer.
\begin{enumerate}
\item[\rm (i)] Let $U$ be an $\R^k$-valued continuous $\{\wt\sF^a_t\}$-adapted process with $\EE[\sup_{0\le t\le T}|U_t|^2]<\infty$, and let $V\in\LL^2_a([0,T];dL;\R^{k\times d})$. Then $M_t:=\int_0^t U_s^{\mathrm{tr}}V_s\dBs$, $t\in[0,T]$, is an $\{\wt\sF^a_t\}$-martingale with $\EE[\sup_{0\le t\le T}|M_t|]<\infty$.
\item[\rm (ii)] Let $U_0\in L^2(\Omega,\wt\sF^a_0,\PP;\R^k)$, $A\in\LL^2_a([0,T];dt;\R^k)$, $D\in\LL^2_a([0,T];dL;\R^k)$ and $\Sigma\in\LL^2_a([0,T];dL;\R^{k\times d})$, and let $U_t:=U_0+\int_0^tA_s\,ds+\int_0^tD_s\dLs+\int_0^t\Sigma_s\dBs$ for $t\in[0,T]$. Then for every $t\in[0,T]$,
\begin{equation}\label{e:4.8b}
\begin{aligned}
\EE\Bigl[\sup_{0\le r\le t}|U_r|^2\Bigr]\le4\Bigl(&\EE[|U_0|^2]+T\,\EE\Bigl[\int_0^t|A_s|^2ds\Bigr]\\
&+T\ka^{-1}\,\EE\Bigl[\int_0^t|D_s|^2\dLs\Bigr]+4\,\EE\Bigl[\int_0^t|\Sigma_s|^2\dLs\Bigr]\Bigr).
\end{aligned}
\end{equation}
\item[\rm (iii)] Let $\Theta=(X,Y,Z)\in\sM_a[0,T]$ be a solution of \eqref{e:3.1} with these coefficients. Then $\EE[\sup_{0\le t\le T}(|X_t|^2+|Y_t|^2)]<\infty$. By Lemma \ref{L:4.3}, this applies to every solution of \eqref{e:4.4}.
\end{enumerate}
\end{lemma}

\begin{proof}
(i) Let $U$ and $V$ be as in the statement. The process $M$ is a continuous local martingale with quadratic variation $\int_0^t|V_s^{\mathrm{tr}}U_s|^2\dLs\le\sup_{r\le T}|U_r|^2\int_0^t|V_s|^2\dLs$. By the Burkholder--Davis--Gundy inequality \cite[Theorem IV.4.1]{RevuzYor1999} and the Cauchy--Schwarz inequality,
\begin{align*}
\EE\Bigl[\sup_{0\le t\le T}|M_t|\Bigr]&\le C\,\EE\Bigl[\sup_{r\le T}|U_r|\Bigl(\int_0^T|V_s|^2\dLs\Bigr)^{1/2}\Bigr]\\
&\le C\Bigl(\EE\Bigl[\sup_{r\le T}|U_r|^2\Bigr]\Bigr)^{1/2}\Bigl(\EE\Bigl[\int_0^T|V_s|^2\dLs\Bigr]\Bigr)^{1/2}<\infty .
\end{align*}
A continuous local martingale that is dominated by an integrable random variable is a martingale.

(ii) Let $U_0,A,D,\Sigma$ be as in the statement and fix $t\in[0,T]$. The inequality $(u_1+u_2+u_3+u_4)^2\le4(u_1^2+u_2^2+u_3^2+u_4^2)$, the Cauchy--Schwarz inequality, the bound $L_{(t-a)^+}\le t\ka^{-1}\le T\ka^{-1}$ from \eqref{e:2.3}, and the Doob maximal inequality for the continuous square integrable martingale $\int_0^\cdot\Sigma_s\dBs$ give
\[
\sup_{0\le r\le t}|U_r|^2\le4\Bigl(|U_0|^2+T\int_0^t|A_s|^2ds+T\ka^{-1}\int_0^t|D_s|^2\dLs+\sup_{0\le r\le t}\Bigl|\int_0^r\Sigma_s\dBs\Bigr|^2\Bigr)
\]
and $\EE\bigl[\sup_{0\le r\le t}\bigl|\int_0^r\Sigma_s\dBs\bigr|^2\bigr]\le4\,\EE\bigl[\int_0^t|\Sigma_s|^2\dLs\bigr]$. Taking expectations gives \eqref{e:4.8b}.

(iii) Let $\Theta$ be a solution of \eqref{e:3.1} with the given coefficients. By Lemma \ref{L:4.4}(i), the forward equation in \eqref{e:4.3} is of the form in (ii), so $\EE[\sup_{0\le t\le T}|X_t|^2]<\infty$ by \eqref{e:4.8b}. For $Y$ we write the backward equation in \eqref{e:4.3} as $Y_t=Y_0-\int_0^tg(s,\Theta_s,\PP_{\Theta_s})ds-\int_0^th(s,\Theta_s,\PP_{\Theta_s})\dLs+\int_0^tZ_s\dBs$, where $Y_0=\phi(X_T,\PP_{X_T})+\int_0^Tg(s,\Theta_s,\PP_{\Theta_s})ds+\int_0^Th(s,\Theta_s,\PP_{\Theta_s})\dLs-\int_0^TZ_s\dBs$ is $\wt\sF^a_0$-measurable and square integrable by Lemma \ref{L:4.4}(i), the Cauchy--Schwarz inequality and the It\^o isometry. Hence $\EE[\sup_{0\le t\le T}|Y_t|^2]<\infty$ by (ii) and Lemma \ref{L:4.4}(i).
\end{proof}

\begin{lemma}\label{L:4.6}
Let $\xi\in L^2(\Omega,\wt\sF^a_0,\PP;\R^n)$. For all inhomogeneous terms satisfying \eqref{e:4.5}, the system \eqref{e:4.4} with $\la=0$ has a unique $L^2$ adapted solution in $\sM_a[0,T]$.
\end{lemma}

\begin{proof}
Let \eqref{e:4.5} hold. For $\la=0$, the system \eqref{e:4.4} reads
\begin{equation}\label{e:4.9a}
\left\{
\begin{aligned}
dX_t&=\bigl[-G^+Y_t+b^0_t\bigr]dt+\bigl[-G^+Y_t+\de^0_t\bigr]\dL+\bigl[-G^+Z_t+\si^0_t\bigr]\dB,\\
-dY_t&=\bigl[GX_t+g^0_t\bigr]dt+\bigl[GX_t+h^0_t\bigr]\dL-Z_t\dB,\\
X_0&=\xi,\qquad Y_T=GX_T+\phi^0 .
\end{aligned}
\right.
\end{equation}
The coefficients do not involve $b,\de,\si,g,h,\phi$, so no hypothesis on them is needed. By \eqref{e:3.2b} we may and do assume that $\de^0=\Rz\de^0$, $\si^0=\Rz\si^0$ and $h^0=\Rz h^0$. Then $\de^0,\si^0,h^0$ belong to the spaces in \eqref{e:4.5} with $dt$ in place of $dL$. The process $t\mapsto t+L_{(t-a)^+}$ is continuous, nondecreasing and $\{\wt\sF^a_t\}$-adapted on $[0,T]$, and $T+L_{(T-a)^+}\le T(1+\ka^{-1})$.
 For $Y\in\R^p$ and $Z\in\R^{p\times d}$ we write $Y^*:=\Pi Y$ and $Z^*:=\Pi Z$ for their parts in the range of $G$, and $Y^{\sperp}:=(I-\Pi)Y$ and $Z^{\sperp}:=(I-\Pi)Z$ for their parts orthogonal to the range of $G$.

(Reduction.) Let $(X,Y,Z)\in\sM_a[0,T]$ be a solution of \eqref{e:4.9a}, and set $V:=GX$. Since $G^+Y=G^+Y^*$, $GG^+Y=Y^*$ and $GG^+Z=Z^*$, we have
\begin{equation}\label{e:4.9b}
dV_t=\bigl[-Y^*_t+Gb^0_t\bigr]dt+\bigl[-Y^*_t+G\de^0_t\bigr]\dL+\bigl[-Z^*_t+G\si^0_t\bigr]\dB,\qquad V_0=G\xi.
\end{equation}
We apply $\Pi$ and $I-\Pi$ to the backward equation in \eqref{e:4.9a}. Since $\Pi G=G$ and $(I-\Pi)G=0$,
\begin{align}
-dY^*_t&=\bigl[V_t+\Pi g^0_t\bigr]dt+\bigl[V_t+\Pi h^0_t\bigr]\dL-Z^*_t\dB,\qquad Y^*_T=V_T+\Pi\phi^0,\label{e:4.9c}\\
-dY^{\sperp}_t&=(I-\Pi)g^0_t\,dt+(I-\Pi)h^0_t\dL-Z^{\sperp}_t\dB,\qquad Y^{\sperp}_T=(I-\Pi)\phi^0 .\label{e:4.9d}
\end{align}
Let $U:=Y^*-V$ and $w:=2Z^*-G\si^0$. Subtracting \eqref{e:4.9b} from \eqref{e:4.9c}, both written in differential form, we obtain for every $t\in[0,T]$
\begin{equation}\label{e:4.9e}
U_t=\Pi\phi^0-\int_t^T\bigl(U_s-\Pi g^0_s-Gb^0_s\bigr)ds-\int_t^T\bigl(U_s-\Pi h^0_s-G\de^0_s\bigr)\dLs-\int_t^Tw_s\dBs .
\end{equation}

(Existence.)
We construct the solution of \eqref{e:4.9e} directly from the martingale representation theorem in the filtration $\{\wt\sF^a_t\}$. Define
\begin{align*}
\eta:={}&e^{-(T+L_{(T-a)^+})}\Pi\phi^0
+\int_0^T e^{-(s+L_{(s-a)^+})}\bigl(\Pi g^0_s+Gb^0_s\bigr)ds\\
&{+}\,\int_0^T e^{-(s+L_{(s-a)^+})}\bigl(\Pi h^0_s+G\de^0_s\bigr)\dLs .
\end{align*}
Since $0\le L_{(T-a)^+}\le T\ka^{-1}$, the Cauchy--Schwarz inequality gives $\eta\in L^2(\Omega,\wt\sF_T^a,\PP;\R^p)$. The martingale representation theorem \cite[Theorem 1.1]{ZhangChenMRT2026}, which is stated for a $d$-dimensional Brownian motion $B$, applied to each component of $\eta$, yields an $\{\wt\sF^a_t\}$-progressively measurable process $H$ with values in $\R^{p\times d}$ and $\EE\bigl[\int_0^T|H_s|^2\,dL_{(s-a)^+}\bigr]<\infty$, unique $dL_{(s-a)^+}\otimes d\PP$-almost everywhere, such that
\[
\EE[\eta\mid\wt\sF_t^a]
=\EE[\eta\mid\wt\sF_0^a]+\int_0^t H_s\,dB_{L_{(s-a)^+}}.
\]
The term $\EE[\eta\mid\wt\sF_0^a]$ is in general not constant, because $\wt\sF_0^a$ contains the path of $L$ on $[0,T-a]$. By \eqref{e:3.2b}, we may take $H=\Rz H$. Set
\begin{align*}
U_t&:=e^{t+L_{(t-a)^+}}\Bigl(\EE[\eta\mid\wt\sF_t^a]-\int_0^t e^{-(s+L_{(s-a)^+})}\bigl(\Pi g^0_s+Gb^0_s\bigr)ds\\
&\mathrel{\phantom{:=}}\phantom{e^{t+L_{(t-a)^+}}\Bigl(}{-}\,\int_0^t e^{-(s+L_{(s-a)^+})}\bigl(\Pi h^0_s+G\de^0_s\bigr)\dLs\Bigr),\\
w_t&:=e^{t+L_{(t-a)^+}}H_t.
\end{align*}
By the product rule for the finite-variation factor $e^{t+L_{(t-a)^+}}$,
\[
dU_t=\bigl(U_t-\Pi g^0_t-Gb^0_t\bigr)dt+\bigl(U_t-\Pi h^0_t-G\de^0_t\bigr)\dL+w_t\dB,
\qquad U_T=\Pi\phi^0.
\]
This is \eqref{e:4.9e} in differential form. Doob's inequality, the finite upper bound for $e^{t+L_{(t-a)^+}}$, and the It\^o isometry show that
$\EE\bigl[\sup_{t\le T}|U_t|^2\bigr]+\EE\bigl[\int_0^T|w_t|^2\,dL_{(t-a)^+}\bigr]<\infty$. Uniqueness holds as well. If $(\widehat U,\widehat w)$ is the difference of two solutions with this integrability, then $e^{-(t+L_{(t-a)^+})}\widehat U_t=-\int_t^Te^{-(s+L_{(s-a)^+})}\widehat w_s\dBs$. Taking conditional expectations given $\wt\sF^a_t$ gives $\widehat U=0$, and then $\widehat w=0$ almost everywhere by the It\^o isometry. Since $H=\Rz H$, also $w_t=\1_{\{R_t^a=0\}}w_t$.
Applying $I-\Pi$ to \eqref{e:4.9e} gives the same equation for $((I-\Pi)U,(I-\Pi)w)$ with $\phi^0$, $g^0$, $h^0$, $b^0$ and $\de^0$ replaced by $\bzero$. By uniqueness, $\Pi U=U$ and $\Pi w=w$.
To construct the orthogonal component, put
$\eta^{\sperp}:=(I-\Pi)\phi^0+\int_0^T(I-\Pi)g_s^0\,ds+\int_0^T(I-\Pi)h_s^0\,dL_{(s-a)^+}$.
By the martingale representation theorem \cite[Theorem 1.1]{ZhangChenMRT2026},
$\EE[\eta^{\sperp}\mid\wt\sF_t^a]=\EE[\eta^{\sperp}\mid\wt\sF_0^a]+\int_0^t Z_s^{\sperp}\,dB_{L_{(s-a)^+}}$.
Set $Y_t^{\sperp}:=\EE[\eta^{\sperp}\mid\wt\sF_t^a]-\int_0^t(I-\Pi)g_s^0\,ds-\int_0^t(I-\Pi)h_s^0\,dL_{(s-a)^+}$ and normalize $Z_t^{\sperp}=\1_{\{R_t^a=0\}}Z_t^{\sperp}$. This pair solves \eqref{e:4.9d}. Uniqueness follows by taking conditional expectations and using uniqueness in martingale representation. Applying $(I-\Pi)$ to the representation proves $(I-\Pi)Y^{\sperp}=Y^{\sperp}$ and $(I-\Pi)Z^{\sperp}=Z^{\sperp}$.

Let $Z^*:=\frac12(w+G\si^0)$ and
\[
M_t:=\int_0^t\bigl(-U_s+Gb^0_s\bigr)ds+\int_0^t\bigl(-U_s+G\de^0_s\bigr)\dLs+\int_0^t\bigl(-Z^*_s+G\si^0_s\bigr)\dBs .
\]
 Define $V_t:=e^{-(t+L_{(t-a)^+})}\bigl(G\xi+\int_0^te^{s+L_{(s-a)^+}}dM_s\bigr)$ and $Y^*:=V+U$. By the It\^o product rule,
  $dV_t=-V_t(dt+dL_{(t-a)^+})+dM_t$.
   Because $-V-U=-Y^*$, this is \eqref{e:4.9b}. Adding \eqref{e:4.9e} in differential form to \eqref{e:4.9b} and using $w+G\si^0-Z^*=Z^*$, we obtain \eqref{e:4.9c}. Set $Y:=Y^*+Y^{\sperp}$ and $Z:=Z^*+Z^{\sperp}$, and define
\[
X_t:=\xi+\int_0^t\bigl[-G^+Y_s+b^0_s\bigr]ds+\int_0^t\bigl[-G^+Y_s+\de^0_s\bigr]\dLs+\int_0^t\bigl[-G^+Z_s+\si^0_s\bigr]\dBs .
\]
Since $\Pi Y=Y^*$ and $\Pi Z=Z^*$, the process $GX$ satisfies the same equation as $V$ in \eqref{e:4.9b}. Hence $GX=V$. Adding \eqref{e:4.9c} and \eqref{e:4.9d}, we obtain $-dY=[GX+g^0]dt+[GX+h^0]\dL-Z\dB$ and $Y_T=GX_T+\phi^0$. Thus \eqref{e:4.9a} holds.
By Lemma \ref{L:4.5b}(ii) applied to the semimartingale $\int_0^\cdot e^{s+L_{(s-a)^+}}dM_s$ and to $X$, and since $e^{t+L_{(t-a)^+}}\le e^{T(1+\ka^{-1})}$, we have $(X,Y,Z)\in\sM_a[0,T]$ with continuous $X$ and $Y$.

(Uniqueness.) Let $(X,Y,Z)$ and $(\wt X,\wt Y,\wt Z)$ be two solutions in $\sM_a[0,T]$, and define the corresponding processes $V,U,w$ and $\wt V,\wt U,\wt w$. By uniqueness for \eqref{e:4.9e}, $U=\wt U$ and $w=\wt w$ almost everywhere, so that $Z^*=\wt Z^*$. By \eqref{e:4.9b}, $\Delta V:=V-\wt V$ satisfies $\Delta V_t=-\int_0^t\Delta V_s\,(ds+dL_{(s-a)^+})$, because $\Delta Y^*=\Delta V$. The Gronwall inequality gives $\Delta V=0$, and then $Y^*=\wt Y^*$. By uniqueness for \eqref{e:4.9d}, $Y^{\sperp}=\wt Y^{\sperp}$ and $Z^{\sperp}=\wt Z^{\sperp}$. Hence $Y=\wt Y$ and $Z=\wt Z$ in the sense of Definition \ref{D:4.2}(ii), and then $X=\wt X$ by the explicit formula for $X$.
\end{proof}

\begin{lemma}\label{L:apriori}
Let $\Delta\Theta=(\Delta X,\Delta Y,\Delta Z)\in\sM_a[0,T]$ be such that $\Delta X$ and $\Delta Y$ have continuous paths and $\EE[\sup_{t\le T}(|\Delta X_t|^2+|\Delta Y_t|^2)]<\infty$. Suppose that there are $\Delta X_0\in L^2(\Omega,\wt\sF^a_0,\PP;\R^n)$, $\mathfrak y\in L^2(\Omega,\wt\sF^a_T,\PP;\R^p)$ and processes $\mathfrak b\in\LL^2_a([0,T];dt;\R^n)$, $\mathfrak g\in\LL^2_a([0,T];dt;\R^p)$, $\mathfrak d\in\LL^2_a([0,T];dL;\R^n)$, $\mathfrak h\in\LL^2_a([0,T];dL;\R^p)$ and $\mathfrak s\in\LL^2_a([0,T];dL;\R^{n\times d})$ such that, for every $t\in[0,T]$, almost surely,
\begin{equation}\label{e:4.16}
\begin{aligned}
\Delta X_t&=\Delta X_0+\int_0^t\mathfrak b_s\,ds+\int_0^t\mathfrak d_s\dLs+\int_0^t\mathfrak s_s\dBs,\\
\Delta Y_t&=\mathfrak y+\int_t^T\mathfrak g_s\,ds+\int_t^T\mathfrak h_s\dLs-\int_t^T\Delta Z_s\dBs .
\end{aligned}
\end{equation}
Suppose further that, for some constants $C_1>0$ and $f\ge0$ and all $0\le r\le t\le T$,
\begin{equation}\label{e:4.17}
\EE\Bigl[\int_r^t\bigl(|\mathfrak b_s|^2+|\mathfrak g_s|^2\bigr)ds\Bigr]+\EE\Bigl[\int_r^t\bigl(|\mathfrak d_s|^2+|\mathfrak h_s|^2+|\mathfrak s_s|^2\bigr)\dLs\Bigr]\le C_1\bigl(\Lambda_{r,t}(\Delta\Theta)+f\bigr),
\end{equation}
where $\Lambda_{r,t}(\Delta\Theta)$ is defined as in Lemma \ref{L:4.4}(ii). Let $C_2:=4C_1(T+T\ka^{-1}+4)$, $C_3:=2C_1(1+\ka^{-1})+\frac12$ and $C_4:=2+(1+2C_3T)e^{C_3T}$. Then
\begin{align}
\EE\Bigl[\sup_{0\le t\le T}|\Delta X_t|^2\Bigr]\le &\;e^{C_2T}\Bigl(4\,\EE[|\Delta X_0|^2]\nonumber\\
& +C_2\Bigl(\int_0^T\EE[|\Delta Y_s|^2]ds+\EE\Bigl[\int_0^T|\Delta Z_s|^2\dLs\Bigr]+f\Bigr)\Bigr),\label{e:4.18}
\end{align}
\begin{equation}\label{e:4.19}
\sup_{0\le t\le T}\EE[|\Delta Y_t|^2]+\EE\Bigl[\int_0^T|\Delta Z_s|^2\dLs\Bigr]\le C_4\Bigl(\EE[|\mathfrak y|^2]+\int_0^T\EE[|\Delta X_s|^2]ds+f\Bigr).
\end{equation}
\end{lemma}

\begin{proof}
Let the assumptions hold. For \eqref{e:4.18}, set $u(t):=\EE[\sup_{r\le t}|\Delta X_r|^2]$ and
\[
N:=\int_0^T\EE[|\Delta Y_s|^2]ds+\EE\Bigl[\int_0^T|\Delta Z_s|^2\dLs\Bigr].
\]
By Lemma \ref{L:4.5b}(ii) and \eqref{e:4.17} with $(r,t)$ replaced by $(0,t)$,
\[
u(t)\le4\,\EE[|\Delta X_0|^2]+4C_1(T+T\ka^{-1}+4)\bigl(\Lambda_{0,t}(\Delta\Theta)+f\bigr),
\]
and $\Lambda_{0,t}(\Delta\Theta)\le\int_0^tu(s)\,ds+N$. Hence $u(t)\le4\,\EE[|\Delta X_0|^2]+C_2(N+f)+C_2\int_0^tu(s)\,ds$. The function $u$ is bounded and nondecreasing, and the Gronwall inequality gives \eqref{e:4.18}.

For \eqref{e:4.19}, we apply the It\^o formula to $|\Delta Y_t|^2$. By Lemma \ref{L:4.5b}(i), the stochastic integral is a martingale. Hence, for every $t\in[0,T]$,
\[
\EE[|\Delta Y_t|^2]+\EE\Bigl[\int_t^T|\Delta Z_s|^2\dLs\Bigr]=\EE[|\mathfrak y|^2]+2\,\EE\Bigl[\int_t^T\langle\Delta Y_s,\mathfrak g_s\rangle ds\Bigr]+2\,\EE\Bigl[\int_t^T\langle\Delta Y_s,\mathfrak h_s\rangle\dLs\Bigr] .
\]
By $2\langle u,v\rangle\le2C_1|u|^2+(2C_1)^{-1}|v|^2$, \eqref{e:2.5} and \eqref{e:4.17}, the last two terms are at most
\[
2C_1(1+\ka^{-1})\int_t^T\EE[|\Delta Y_s|^2]ds+\frac12\bigl(\Lambda_{t,T}(\Delta\Theta)+f\bigr).
\]
We absorb $\frac12\EE\bigl[\int_t^T|\Delta Z_s|^2\dLs\bigr]$ into the left-hand side and obtain
\[
\EE[|\Delta Y_t|^2]+\frac12\,\EE\Bigl[\int_t^T|\Delta Z_s|^2\dLs\Bigr]\le J+C_3\int_t^T\EE[|\Delta Y_s|^2]ds,
\]
where $J:=\EE[|\mathfrak y|^2]+\frac12f+\frac12\int_0^T\EE[|\Delta X_s|^2]ds$.
The Gronwall inequality gives $\EE[|\Delta Y_t|^2]\le Je^{C_3T}$ for all $t$. Taking $t=0$ and using this bound, we get $\frac12\EE\bigl[\int_0^T|\Delta Z_s|^2\dLs\bigr]\le J(1+C_3Te^{C_3T})$. Adding the two bounds and using $J\le\EE[|\mathfrak y|^2]+\int_0^T\EE[|\Delta X_s|^2]ds+f$ gives \eqref{e:4.19}.
\end{proof}

The next lemma is the key step of the method of continuation. The method was introduced by Hu and Peng \cite{HuPeng1995} for fully coupled FBSDEs driven by Brownian motion, and it was developed further by Yong \cite{Yong1997} and Peng and Wu \cite{PengWu1999}. It was used in \cite{ZhangChenFBSDE2024} for FBSDEs driven by sub-diffusions, and in \cite{BensoussanYamZhang2015} for MF-FBSDEs driven by Brownian motion.

\begin{lemma}\label{L:step}
Suppose that Hypothesis \ref{H:3.1} holds, and let $\xi\in L^2(\Omega,\wt\sF^a_0,\PP;\R^n)$. Set $c_0:=\beta_2\wedge|G|^{-2}$ if Hypothesis \ref{H:3.1}(v)(a) holds, and $c_0:=\beta_1\wedge\al\wedge1$ otherwise, in which case Hypothesis \ref{H:3.1}(v)(b) holds. Then $c_0>0$, and there is a constant $\varepsilon_0\in(0,\frac12]$, defined in \eqref{e:4.30} below, which depends only on $T,\ka,K,|G|,|G^+|$ and $c_0$ and not on $\la_0$ or $\xi$, with the following property. Suppose that for some $\la_0\in[0,1)$ and for all inhomogeneous terms satisfying \eqref{e:4.5}, the system \eqref{e:4.4} with $\la=\la_0$ has a unique $L^2$ adapted solution in $\sM_a[0,T]$. Then for every $\la\in[\la_0,(\la_0+\varepsilon_0)\wedge1]$ and all inhomogeneous terms satisfying \eqref{e:4.5}, the system \eqref{e:4.4} has a unique $L^2$ adapted solution in $\sM_a[0,T]$.
\end{lemma}

\begin{proof}
Let Hypothesis \ref{H:3.1} hold, let $\la_0\in[0,1)$ be as in the statement, and fix $\varepsilon\in(0,\varepsilon_0]$ with $\la_0+\varepsilon\le1$. Fix inhomogeneous terms $b^0,g^0,\de^0,\si^0,h^0,\phi^0$ satisfying \eqref{e:4.5}. For $\Theta=(X,Y,Z)\in\sM_a[0,T]$ we write $\|\Theta\|^2:=\|\Theta\|^2_{\sM_a[0,T]}=\EE[|X_T|^2]+\Lambda_{0,T}(\Theta)$, where $\Lambda_{0,T}$ is as in Lemma \ref{L:4.4}(ii).

(Definition of the map $\Phi$.) Let $\theta=(x,y,z)\in\sM_a[0,T]$. Define
\begin{equation}\label{e:4.20}
\begin{aligned}
\wt b^0_t&:=\varepsilon\bigl(b(t,\theta_t,\PP_{\theta_t})+G^+y_t\bigr)+b^0_t,&
\wt g^0_t&:=\varepsilon\bigl(g(t,\theta_t,\PP_{\theta_t})-Gx_t\bigr)+g^0_t,\\
\wt\de^0_t&:=\varepsilon\bigl(\de(t,\theta_t,\PP_{\theta_t})+G^+y_t\bigr)+\de^0_t,&
\wt h^0_t&:=\varepsilon\bigl(h(t,\theta_t,\PP_{\theta_t})-Gx_t\bigr)+h^0_t,\\
\wt\si^0_t&:=\varepsilon\bigl(\si(t,\theta_t,\PP_{\theta_t})+G^+z_t\bigr)+\si^0_t,&
\wt\phi^0&:=\varepsilon\bigl(\phi(x_T,\PP_{x_T})-Gx_T\bigr)+\phi^0 .
\end{aligned}
\end{equation}
By Lemma \ref{L:4.4}(i) and \eqref{e:2.5}, these terms satisfy \eqref{e:4.5}. By assumption, the system \eqref{e:4.4} with $\la=\la_0$ and with the inhomogeneous terms \eqref{e:4.20} has a unique $L^2$ adapted solution $\Theta=(X,Y,Z)\in\sM_a[0,T]$. Explicitly, $\Theta$ solves
\begin{equation}\label{e:4.21}
\left\{
\begin{aligned}
dX_t&=\bigl[-(1-\la_0)G^+Y_t+\la_0\,b(t,\Theta_t,\PP_{\Theta_t})+\varepsilon\bigl(G^+y_t+b(t,\theta_t,\PP_{\theta_t})\bigr)+b^0_t\bigr]dt\\
&\quad+\bigl[-(1-\la_0)G^+Y_t+\la_0\,\de(t,\Theta_t,\PP_{\Theta_t})+\varepsilon\bigl(G^+y_t+\de(t,\theta_t,\PP_{\theta_t})\bigr)+\de^0_t\bigr]\dL\\
&\quad+\bigl[-(1-\la_0)G^+Z_t+\la_0\,\si(t,\Theta_t,\PP_{\Theta_t})+\varepsilon\bigl(G^+z_t+\si(t,\theta_t,\PP_{\theta_t})\bigr)+\si^0_t\bigr]\dB,\\
-dY_t&=\bigl[(1-\la_0)GX_t+\la_0\,g(t,\Theta_t,\PP_{\Theta_t})+\varepsilon\bigl(-Gx_t+g(t,\theta_t,\PP_{\theta_t})\bigr)+g^0_t\bigr]dt\\
&\quad+\bigl[(1-\la_0)GX_t+\la_0\,h(t,\Theta_t,\PP_{\Theta_t})+\varepsilon\bigl(-Gx_t+h(t,\theta_t,\PP_{\theta_t})\bigr)+h^0_t\bigr]\dL\\
&\quad-Z_t\dB,\\
X_0&=\xi,\qquad Y_T=\la_0\,\phi(X_T,\PP_{X_T})+(1-\la_0)GX_T+\varepsilon\bigl(\phi(x_T,\PP_{x_T})-Gx_T\bigr)+\phi^0 .
\end{aligned}
\right.
\end{equation}
This defines a map $\Phi:\sM_a[0,T]\to\sM_a[0,T]$ by $\Phi(\theta):=\Theta$.

(The fixed points of $\Phi$.) If $\theta=\Phi(\theta)$, then substituting $\theta=\Theta$ into \eqref{e:4.21} shows that $\Theta$ solves \eqref{e:4.4} with $\la=\la_0+\varepsilon$ and the original inhomogeneous terms. Conversely, if $\Theta\in\sM_a[0,T]$ solves \eqref{e:4.4} with $\la=\la_0+\varepsilon$, then $\Theta$ solves \eqref{e:4.21} with $\theta:=\Theta$. By the uniqueness assumption at $\la_0$, $\Theta=\Phi(\Theta)$. Hence the solutions of \eqref{e:4.4} with $\la=\la_0+\varepsilon$ are exactly the fixed points of $\Phi$. It remains to show that $\Phi$ is a contraction. The claim for $\la\in[\la_0,(\la_0+\varepsilon_0)\wedge1]$ then follows by taking $\varepsilon:=\la-\la_0$; the case $\la=\la_0$ is the assumption.

(The difference system.) Let $\theta=(x,y,z)$ and $\wt\theta=(\wt x,\wt y,\wt z)$ be in $\sM_a[0,T]$, and let $\Theta=\Phi(\theta)$ and $\wt\Theta=\Phi(\wt\theta)$. Set $\Delta X:=X-\wt X$, $\Delta Y:=Y-\wt Y$, $\Delta Z:=Z-\wt Z$, $\Delta x:=x-\wt x$, $\Delta y:=y-\wt y$, $\Delta z:=z-\wt z$, $\Delta\Theta:=(\Delta X,\Delta Y,\Delta Z)$ and $\Delta\theta:=(\Delta x,\Delta y,\Delta z)$. For $\psi=b,g,\de,\si,h$, set
\[
\Delta\bar\psi_t:=\psi(t,\Theta_t,\PP_{\Theta_t})-\psi(t,\wt\Theta_t,\PP_{\wt\Theta_t}),\qquad
\Delta\psi_t:=\psi(t,\theta_t,\PP_{\theta_t})-\psi(t,\wt\theta_t,\PP_{\wt\theta_t}),
\]
and
\[
\Delta\bar\phi:=\phi(X_T,\PP_{X_T})-\phi(\wt X_T,\PP_{\wt X_T}),\qquad
\Delta\phi:=\phi(x_T,\PP_{x_T})-\phi(\wt x_T,\PP_{\wt x_T}).
\]
Then
\begin{equation}\label{e:4.22}
\left\{
\begin{aligned}
d(\Delta X_t)&=\bigl[-(1-\la_0)G^+\Delta Y_t+\la_0\Delta\bar b_t+\varepsilon(G^+\Delta y_t+\Delta b_t)\bigr]dt\\
&\quad+\bigl[-(1-\la_0)G^+\Delta Y_t+\la_0\Delta\bar\de_t+\varepsilon(G^+\Delta y_t+\Delta\de_t)\bigr]\dL\\
&\quad+\bigl[-(1-\la_0)G^+\Delta Z_t+\la_0\Delta\bar\si_t+\varepsilon(G^+\Delta z_t+\Delta\si_t)\bigr]\dB,\\
-d(\Delta Y_t)&=\bigl[(1-\la_0)G\Delta X_t+\la_0\Delta\bar g_t+\varepsilon(-G\Delta x_t+\Delta g_t)\bigr]dt\\
&\quad+\bigl[(1-\la_0)G\Delta X_t+\la_0\Delta\bar h_t+\varepsilon(-G\Delta x_t+\Delta h_t)\bigr]\dL-\Delta Z_t\dB,\\
\Delta X_0&=0,\qquad\Delta Y_T=\la_0\Delta\bar\phi+(1-\la_0)G\Delta X_T+\varepsilon(\Delta\phi-G\Delta x_T).
\end{aligned}
\right.
\end{equation}

(Integration by parts.) We apply the It\^o product formula to $\langle \Delta X_t,G^{\mathrm{tr}}\Delta Y_t\rangle$ on $[0,T]$. The quadratic covariation term is $\int_0^T\langle \Delta\Sigma_t,G^{\mathrm{tr}}\Delta Z_t\rangle\dL$, where $\Delta\Sigma_t:=-(1-\la_0)G^+\Delta Z_t+\la_0\Delta\bar\si_t+\varepsilon(G^+\Delta z_t+\Delta\si_t)$ is the integrand of the stochastic integral in the forward equation of \eqref{e:4.22}. This holds because the components of $B_{L_{(t-a)^+}}$ have quadratic variation $L_{(t-a)^+}$ and vanishing cross variations. The two stochastic integrals that appear are martingales by Lemma \ref{L:4.5b}(i). Indeed, by Lemmas \ref{L:4.3} and \ref{L:4.5b}(iii), $\EE[\sup_{t\le T}(|\Delta X_t|^2+|\Delta Y_t|^2)]<\infty$, and $\Delta Z$ and $\Delta\Sigma$ belong to $\LL^2_a([0,T];dL)$. Using $GG^+=\Pi$, $\langle Gu,v\rangle=\langle u,G^{\mathrm{tr}}v\rangle$ and $\Delta X_0=0$, we obtain
\begin{equation}\label{e:4.23}
\begin{aligned}
&\EE\bigl[\langle G\Delta X_T,\Delta Y_T\rangle\bigr]\\
&=\la_0\Bigl\{\EE\Bigl[\int_0^T\bigl(\langle \Delta\bar b_t,G^{\mathrm{tr}}\Delta Y_t\rangle-\langle\Delta\bar g_t,G\Delta X_t\rangle\bigr)dt\Bigr]\\
&\qquad\quad+\EE\Bigl[\int_0^T\bigl(\langle \Delta\bar\de_t,G^{\mathrm{tr}}\Delta Y_t\rangle+\langle \Delta\bar\si_t,G^{\mathrm{tr}}\Delta Z_t\rangle-\langle\Delta\bar h_t,G\Delta X_t\rangle\bigr)\dL\Bigr]\Bigr\}\\
&\quad-(1-\la_0)\,\EE\Bigl[\int_0^T\bigl(|G\Delta X_t|^2+|\Pi\Delta Y_t|^2\bigr)dt\Bigr]\\
&\quad-(1-\la_0)\,\EE\Bigl[\int_0^T\bigl(|G\Delta X_t|^2+|\Pi\Delta Y_t|^2+|\Pi\Delta Z_t|^2\bigr)\dL\Bigr]\\
&\quad+I_1+I_2+I_3+I_4,
\end{aligned}
\end{equation}
where
\begin{align*}
I_1&:=\varepsilon\,\EE\Bigl[\int_0^T\bigl(\langle G^+\Delta y_t,G^{\mathrm{tr}}\Delta Y_t\rangle+\langle G\Delta X_t,G\Delta x_t\rangle\bigr)dt\Bigr],\\
I_2&:=\varepsilon\,\EE\Bigl[\int_0^T\bigl(\langle G^+\Delta y_t,G^{\mathrm{tr}}\Delta Y_t\rangle+\langle G\Delta X_t,G\Delta x_t\rangle+\langle G^+\Delta z_t,G^{\mathrm{tr}}\Delta Z_t\rangle\bigr)\dL\Bigr],\\
I_3&:=\varepsilon\,\EE\Bigl[\int_0^T\bigl(\langle\Delta b_t,G^{\mathrm{tr}}\Delta Y_t\rangle-\langle\Delta g_t,G\Delta X_t\rangle\bigr)dt\Bigr],\\
I_4&:=\varepsilon\,\EE\Bigl[\int_0^T\bigl(\langle\Delta\de_t,G^{\mathrm{tr}}\Delta Y_t\rangle+\langle\Delta\si_t,G^{\mathrm{tr}}\Delta Z_t\rangle-\langle\Delta h_t,G\Delta X_t\rangle\bigr)\dL\Bigr] .
\end{align*}
We also set $I_5:=-\varepsilon\,\EE\bigl[\langle G\Delta X_T,\Delta\phi-G\Delta x_T\rangle\bigr]$.

(Use of the monotonicity condition.) Let $\sC_X(\Delta\Theta)$ and $\sC_{YZ}(\Delta\Theta)$ be as in Lemma \ref{L:4.5}. Set $\sC_*:=\sC_{YZ}(\Delta\Theta)$ if Hypothesis \ref{H:3.1}(v)(a) holds, and $\sC_*:=\sC_X(\Delta\Theta)+\EE[|G\Delta X_T|^2]$ otherwise. By \eqref{e:4.22}, $\EE\bigl[\langle G\Delta X_T,\Delta Y_T\rangle\bigr]+I_5=\la_0\EE\bigl[\langle G\Delta X_T,\Delta\bar\phi\rangle\bigr]+(1-\la_0)\EE[|G\Delta X_T|^2]$. By \eqref{e:3.5}, the right-hand side is at least $(\la_0\al+1-\la_0)\EE[|G\Delta X_T|^2]\ge(\al\wedge1)\,\EE[|G\Delta X_T|^2]$. By Lemma \ref{L:4.5}, the expression in the curly braces in \eqref{e:4.23} is at most $-\beta_1\sC_X(\Delta\Theta)-\beta_2\sC_{YZ}(\Delta\Theta)$. By \eqref{e:3.0}, $|\Pi\Delta Y_t|^2\ge|G|^{-2}|G^{\mathrm{tr}}\Delta Y_t|^2$ and $|\Pi\Delta Z_t|^2\ge|G|^{-2}|G^{\mathrm{tr}}\Delta Z_t|^2$. We substitute these bounds into \eqref{e:4.23} and drop the nonpositive term $-(1-\la_0)\EE\bigl[\int_0^T(|G\Delta X_t|^2+|\Pi\Delta Y_t|^2)\dL\bigr]$. Since $\la_0\beta_1+(1-\la_0)\ge\beta_1\wedge1$ and $\la_0\beta_2+(1-\la_0)|G|^{-2}\ge\beta_2\wedge|G|^{-2}$, we arrive at
\begin{equation}\label{e:4.24}
(\al\wedge1)\,\EE[|G\Delta X_T|^2]+(\beta_1\wedge1)\,\sC_X(\Delta\Theta)+(\beta_2\wedge|G|^{-2})\,\sC_{YZ}(\Delta\Theta)\le\sum_{k=1}^5I_k .
\end{equation}
The three terms on the left-hand side are nonnegative. If Hypothesis \ref{H:3.1}(v)(a) holds, we keep only the third term. Otherwise we keep only the first two terms. By the definitions of $c_0$ and $\sC_*$, we obtain in both cases
\begin{equation}\label{e:4.24b}
c_0\,\sC_*\le\sum_{k=1}^5|I_k| .
\end{equation}
The terms with the factor $(1-\la_0)$ in \eqref{e:4.23} are essential here. Without them, the coefficients in \eqref{e:4.24} would vanish at $\la_0=0$.

(Bounds for $I_1,\dots,I_5$.) We use $|\langle u,v\rangle|\le|u|^2+\frac14|v|^2$, where $v$ is one of $G\Delta X_t$, $G^{\mathrm{tr}}\Delta Y_t$ and $G^{\mathrm{tr}}\Delta Z_t$, the bound \eqref{e:2.5}, and Lemma \ref{L:4.4}(ii) for $\theta$ and $\wt\theta$. By \eqref{e:2.5}, $\EE\bigl[\int_0^T|G^{\mathrm{tr}}\Delta Y_t|^2\dL\bigr]\le\ka^{-1}\int_0^T\EE[|G^{\mathrm{tr}}\Delta Y_t|^2]dt$, and likewise for $G\Delta X$. For the integrals with respect to $dt$,
\begin{align*}
|I_1+I_3|\le\;&\frac\varepsilon2\bigl(\sC_X(\Delta\Theta)+\sC_{YZ}(\Delta\Theta)\bigr)\\
&+\varepsilon\,\EE\Bigl[\int_0^T\bigl(|G^+|^2|\Delta y_t|^2+|\Delta b_t|^2+|G|^2|\Delta x_t|^2+|\Delta g_t|^2\bigr)dt\Bigr],
\end{align*}
and the last integral is at most $(|G^+|^2+|G|^2+16K^2(\ka\vee\ka^{-1}))\Lambda_{0,T}(\Delta\theta)$ by \eqref{e:4.6}. For the integrals with respect to $dL_{(t-a)^+}$, in the same way,
\begin{align*}
|I_2+I_4|\le\;&\frac\varepsilon2(\ka\vee\ka^{-1})\bigl(\sC_X(\Delta\Theta)+\sC_{YZ}(\Delta\Theta)\bigr)\\
&+\varepsilon\,\EE\Bigl[\int_0^T\bigl(|G^+|^2|\Delta y_t|^2+|G|^2|\Delta x_t|^2+|G^+|^2|\Delta z_t|^2\bigr)\dL\Bigr]\\
&+\varepsilon\,\EE\Bigl[\int_0^T\bigl(|\Delta\de_t|^2+|\Delta\si_t|^2+|\Delta h_t|^2\bigr)\dL\Bigr] ,
\end{align*}
and the sum of the last two integrals is at most $(\ka\vee\ka^{-1})\bigl(|G^+|^2+|G|^2+24K^2\bigr)\Lambda_{0,T}(\Delta\theta)$ by \eqref{e:2.5} and \eqref{e:4.8}. Let $C_5:=(1+\ka\vee\ka^{-1})(1+|G|^2+|G^+|^2+40K^2)$. Then
\[
|I_1+I_2+I_3+I_4|\le\varepsilon C_5\bigl(\sC_X(\Delta\Theta)+\sC_{YZ}(\Delta\Theta)+\Lambda_{0,T}(\Delta\theta)\bigr).
\]
By \eqref{e:4.7},
\[
|I_5|\le\varepsilon\,|G|\,\bigl(\EE[|\Delta X_T|^2]\bigr)^{1/2}\Bigl(\bigl(\EE[|\Delta\phi|^2]\bigr)^{1/2}+|G|\bigl(\EE[|\Delta x_T|^2]\bigr)^{1/2}\Bigr)\le\frac{\varepsilon C_6}2\bigl(\EE[|\Delta X_T|^2]+\EE[|\Delta x_T|^2]\bigr),
\]
with $C_6:=|G|(2K+|G|)$. Since $\sC_X(\Delta\Theta)+\sC_{YZ}(\Delta\Theta)\le|G|^2\Lambda_{0,T}(\Delta\Theta)$, we conclude with $C_7:=C_5(1+|G|^2)+C_6$ that
\begin{equation}\label{e:4.25}
\sum_{k=1}^5|I_k|\le\varepsilon C_7\bigl(\|\Delta\Theta\|^2+\|\Delta\theta\|^2\bigr).
\end{equation}

(Control of the remaining components.) We apply Lemma \ref{L:apriori} to $\Delta\Theta$, with $\Delta X_0=0$ and with $\mathfrak b,\mathfrak d,\mathfrak s,\mathfrak g,\mathfrak h$ the coefficients in \eqref{e:4.22} and $\mathfrak y:=\Delta Y_T$. Each of these five processes is a sum of four terms, so $|u_1+u_2+u_3+u_4|^2\le4\sum_i|u_i|^2$ applies. By Lemma \ref{L:4.4}(ii) for $(\Theta,\wt\Theta)$ and $(\theta,\wt\theta)$, by $\la_0\le1$ and $\varepsilon\le1$, and by the bounds $\EE\bigl[\int_r^t|\Delta Y_s|^2\dLs\bigr]\le\ka^{-1}\Lambda_{r,t}(\Delta\Theta)$ and the corresponding bound for $\Delta y$, condition \eqref{e:4.17} holds with
\[
C_1:=20\,(\ka\vee\ka^{-1})(|G|^2+|G^+|^2+8K^2),\qquad f:=\varepsilon^2\,\Lambda_{0,T}(\Delta\theta)\le\varepsilon^2\|\Delta\theta\|^2 .
\]
Moreover, by \eqref{e:4.7},
\[
\EE[|\mathfrak y|^2]\le C_8\bigl(\EE[|\Delta X_T|^2]+\varepsilon^2\,\EE[|\Delta x_T|^2]\bigr),\qquad C_8:=4(4K^2+|G|^2).
\]
Let $C_2$ and $C_4$ be as in Lemma \ref{L:apriori}. We claim that there is a constant $C_9$ depending only on $T,\ka,K,|G|$ and $|G^+|$ such that
\begin{equation}\label{e:4.26}
\|\Delta\Theta\|^2\le C_9\bigl(\sC_*+\varepsilon^2\|\Delta\theta\|^2\bigr).
\end{equation}
{\em Case (a): Hypothesis \ref{H:3.1}(v)(a) holds.} Then $n\ge p$ and $\sC_*=\sC_{YZ}(\Delta\Theta)$. By \eqref{e:3.0b}, $\int_0^T\EE[|\Delta Y_t|^2]dt+\EE\bigl[\int_0^T|\Delta Z_t|^2\dL\bigr]\le |G^+|^2\sC_*$. By \eqref{e:4.18}, $\EE[\sup_{t\le T}|\Delta X_t|^2]\le e^{C_2T}C_2(|G^+|^2\sC_*+\varepsilon^2\|\Delta\theta\|^2)$. Since $\|\Delta\Theta\|^2\le(1+T)\,\EE[\sup_{t\le T}|\Delta X_t|^2]+|G^+|^2\sC_*$, \eqref{e:4.26} holds with $C_9:=(1+T)(1+|G^+|^2)(1+C_2)e^{C_2T}$.

{\em Case (b): Hypothesis \ref{H:3.1}(v)(a) does not hold.} Then Hypothesis \ref{H:3.1}(v)(b) holds, so $n\le p$, and $\sC_*=\sC_X(\Delta\Theta)+\EE[|G\Delta X_T|^2]$. By \eqref{e:3.0b}, $\int_0^T\EE[|\Delta X_t|^2]dt\le |G^+|^2\sC_X(\Delta\Theta)\le |G^+|^2\sC_*$ and $\EE[|\Delta X_T|^2]\le |G^+|^2\EE[|G\Delta X_T|^2]\le |G^+|^2\sC_*$. By \eqref{e:4.19},
\begin{align*}
&\sup_{0\le t\le T}\EE[|\Delta Y_t|^2]+\EE\Bigl[\int_0^T|\Delta Z_t|^2\dL\Bigr]\\
&\qquad\le C_4\Bigl(C_8\bigl(\EE[|\Delta X_T|^2]+\varepsilon^2\|\Delta\theta\|^2\bigr)+\int_0^T\EE[|\Delta X_t|^2]dt+\varepsilon^2\|\Delta\theta\|^2\Bigr).
\end{align*}
Since $\|\Delta\Theta\|^2\le\EE[|\Delta X_T|^2]+\int_0^T\EE[|\Delta X_t|^2]dt+T\sup_{0\le t\le T}\EE[|\Delta Y_t|^2]+\EE\bigl[\int_0^T|\Delta Z_t|^2\dL\bigr]$, \eqref{e:4.26} holds with $C_9:=2(1+|G^+|^2)(1+T)C_4(1+C_8)$.

(Conclusion.) Combining \eqref{e:4.24b}, \eqref{e:4.25} and \eqref{e:4.26}, and using $\varepsilon\le1$, we get
\[
c_0\,\sC_*\le\varepsilon C_7\bigl(C_9\sC_*+C_9\varepsilon^2\|\Delta\theta\|^2+\|\Delta\theta\|^2\bigr)\le\varepsilon C_7C_9\sC_*+\varepsilon C_7(1+C_9)\|\Delta\theta\|^2 .
\]
Set
\begin{equation}\label{e:4.30}
C_{10}:=C_9\Bigl(\frac{2C_7(1+C_9)}{c_0}+1\Bigr),\qquad
\varepsilon_0:=\frac{c_0}{2C_7C_9}\wedge\frac1{2C_{10}}\wedge\frac12.
\end{equation}
For $\varepsilon\le\varepsilon_0$ we have $\varepsilon C_7C_9\le c_0/2$, hence $\sC_*\le2c_0^{-1}\varepsilon C_7(1+C_9)\|\Delta\theta\|^2$. By \eqref{e:4.26} and $\varepsilon^2\le\varepsilon$, $\|\Delta\Theta\|^2\le C_{10}\,\varepsilon\,\|\Delta\theta\|^2$. Since $\varepsilon\le1/(2C_{10})$, we conclude that $\|\Phi(\theta)-\Phi(\wt\theta)\|\le2^{-1/2}\|\theta-\wt\theta\|$.
By Lemma \ref{L:4.1} and the Banach fixed point theorem, $\Phi$ has a unique fixed point in $\sM_a[0,T]$. As shown above, this fixed point is the unique solution of \eqref{e:4.4} with $\la=\la_0+\varepsilon$.
\end{proof}

\begin{theorem}\label{T:main}
Suppose that Hypothesis \ref{H:3.1} holds. Then for all $\xi\in L^2(\Omega,\wt\sF^a_0,\PP;\R^n)$ and all inhomogeneous terms satisfying \eqref{e:4.5}, the system \eqref{e:4.4} with $\la=1$ has a unique $L^2$ adapted solution in $\sM_a[0,T]$.
\end{theorem}

\begin{proof}
Let Hypothesis \ref{H:3.1} hold. By Lemma \ref{L:4.6}, the assumption of Lemma \ref{L:step} holds with $\la_0=0$. Let $\varepsilon_0$ be the constant \eqref{e:4.30}. It does not depend on $\la_0$. Applying Lemma \ref{L:step} successively with $\la_0=0,\varepsilon_0,2\varepsilon_0,\dots$, we obtain existence and uniqueness for every $\la\in[0,1]$ after finitely many steps.
\end{proof}

\begin{corollary}\label{C:main}
Suppose that Hypothesis \ref{H:3.1} holds. Then for all $\xi\in L^2(\Omega,\wt\sF^a_0,\PP;\R^n)$, the MF-FBSDE \eqref{e:3.1} has a unique $L^2$ adapted solution $\Theta=(X,Y,Z)$ in $\sM_a[0,T]$.
\end{corollary}

\begin{proof}
Let Hypothesis \ref{H:3.1} hold. The system \eqref{e:3.1} is \eqref{e:4.4} with $\la=1$ and vanishing inhomogeneous terms. The claim follows from Theorem \ref{T:main}.
\end{proof}

\begin{remark}\label{R:4.10}
(The reversed monotonicity conditions.) Corollary \ref{C:main} and Theorem \ref{T:stab} also hold when all inequalities in Hypothesis \ref{H:3.1}(iii) and (iv) are reversed, that is, when \eqref{e:3.3} holds with $\ge\beta_1\EE[|G\Delta X|^2]+\beta_2(\EE[|G^{\mathrm{tr}}\Delta Y|^2]+\ka^{-1}\EE[|G^{\mathrm{tr}}\Delta Z|^2])$ and \eqref{e:3.5} holds with $\le-\al\,\EE[|G(X_1-X_2)|^2]$, while Hypothesis \ref{H:3.1}(v) is unchanged. These reversed conditions are the analogue of \cite[Hypothesis 3.9 and Remark 3.10]{ZhangChenFBSDE2024}. Indeed, let $\iota(x,y,z):=(x,-y,-z)$ and let $\iota_\#\mu$ denote the image of a measure $\mu$ under $\iota$. For $\psi=b,\de,\si$ and $\psi=g,h$ define
\begin{align*}
\bar\psi(t,x,y,z,\mu)&:=\psi(t,\iota(x,y,z),\iota_\#\mu)&&(\psi=b,\de,\si),\\
\bar\psi(t,x,y,z,\mu)&:=-\psi(t,\iota(x,y,z),\iota_\#\mu)&&(\psi=g,h),
\end{align*}
and $\bar\phi(x,\bar\mu):=-\phi(x,\bar\mu)$. Since $\iota$ is a linear isometry, $\cW_2(\iota_\#\mu_1,\iota_\#\mu_2)=\cW_2(\mu_1,\mu_2)$. Hence $(\bar b,\bar\de,\bar\si,\bar g,\bar h,\bar\phi)$ satisfies Hypothesis \ref{H:3.1}(i) and (ii) with the same constant $K$. A triple $(X,Y,Z)$ solves \eqref{e:3.1} with the original coefficients if and only if $(X,-Y,-Z)$ solves \eqref{e:3.1} with the coefficients $(\bar b,\bar\de,\bar\si,\bar g,\bar h,\bar\phi)$, because $\PP_{(X_t,-Y_t,-Z_t)}=\iota_\#\PP_{(X_t,Y_t,Z_t)}$ and $Z=\Rz Z$ if and only if $-Z=\Rz(-Z)$. Moreover, $\langle\Delta\bar b,G^{\mathrm{tr}}\Delta\bar Y\rangle-\langle\Delta\bar g,G\Delta X\rangle=-(\langle \Delta b,G^{\mathrm{tr}}\Delta Y\rangle-\langle\Delta g,G\Delta X\rangle)$, where $\bar Y=-Y$, and the same identities hold for the terms with $\de,\si,h$ and for $\phi$. Since $|G^{\mathrm{tr}}\Delta\bar Y|=|G^{\mathrm{tr}}\Delta Y|$ and $|G^{\mathrm{tr}}\Delta\bar Z|=|G^{\mathrm{tr}}\Delta Z|$, the reversed conditions for $(b,\de,\si,g,h,\phi)$ are exactly \eqref{e:3.3} and \eqref{e:3.5} for $(\bar b,\bar\de,\bar\si,\bar g,\bar h,\bar\phi)$. Corollary \ref{C:main} and Theorem \ref{T:stab}, applied to these coefficients, give the claim.
\end{remark}

\begin{remark}\label{R:dims}
(The role of Lemma \ref{L:apriori}.) Lemma \ref{L:apriori} provides the estimates for the components that the monotonicity condition does not control; see Remark \ref{R:3.3}(i). It applies although $b$ and $g$ depend on $Z$, because Lemma \ref{L:4.4}(ii) bounds the differences of all coefficients by a multiple of $\Lambda_{r,t}(\Delta\Theta)$. This bound uses the normalization of $Z$ through \eqref{e:3.6}.
\end{remark}

\section{Stability}\label{S5}

In this section we show that the solution of \eqref{e:3.1} depends continuously on the initial datum $\xi$ and on the terminal function $\phi$. In Theorem \ref{T:stab}, the coefficients $b,g,\de,\si,h$ are fixed. Perturbations of these coefficients produce additional source terms in the equations for the differences of two solutions. Their treatment requires further estimates, and we do not pursue it in this paper. For two terminal functions $\phi^{(1)}$ and $\phi^{(2)}$ we set
\begin{equation}\label{e:5.1}
\|\phi^{(1)}-\phi^{(2)}\|_\infty(\omega):=\sup_{(x,\bar\mu)\in\R^n\times\cP_2(\R^n)}\bigl|\phi^{(1)}(\omega,x,\bar\mu)-\phi^{(2)}(\omega,x,\bar\mu)\bigr| .
\end{equation}
Under Hypothesis \ref{H:3.1}(ii), $\phi^{(1)}-\phi^{(2)}$ is continuous in $(x,\bar\mu)$ for $\omega\in\Omega_0$, and $\R^n\times\cP_2(\R^n)$ is separable. Hence the supremum in \eqref{e:5.1} can be taken over a countable set, and $\|\phi^{(1)}-\phi^{(2)}\|_\infty$ is a $[0,\infty]$-valued $\wt\sF^a_T$-measurable random variable.

\begin{theorem}\label{T:stab}
Let $\phi^{(1)}$ and $\phi^{(2)}$ be two terminal functions. Suppose that $(b,\de,\si,g,h,\phi^{(1)})$ and $(b,\de,\si,g,h,\phi^{(2)})$ both satisfy Hypothesis \ref{H:3.1} with the same matrix $G$ and the same constants $K$, $\beta_1$, $\beta_2$ and $\al$. Let $\xi^{(1)},\xi^{(2)}\in L^2(\Omega,\wt\sF^a_0,\PP;\R^n)$. For $i=1,2$, let $\Theta^{(i)}=(X^{(i)},Y^{(i)},Z^{(i)})\in\sM_a[0,T]$ be the solution of \eqref{e:3.1} with initial datum $\xi^{(i)}$ and terminal function $\phi^{(i)}$. Set $\Delta X:=X^{(1)}-X^{(2)}$, $\Delta Y:=Y^{(1)}-Y^{(2)}$ and $\Delta Z:=Z^{(1)}-Z^{(2)}$. Then there is a constant $C>0$ that depends only on $T,\ka,K,|G|,|G^+|$ and on the constant $c_0$ of Lemma \ref{L:step}, such that
\begin{equation}\label{e:5.2}
\begin{aligned}
&\EE\Bigl[\sup_{0\le t\le T}\bigl(|\Delta X_t|^2+|\Delta Y_t|^2\bigr)\Bigr]+\EE\Bigl[\int_0^T|\Delta Z_t|^2\dL\Bigr]\\
&\qquad\le C\Bigl(\EE[|\xi^{(1)}-\xi^{(2)}|^2]+\EE\bigl[\|\phi^{(1)}-\phi^{(2)}\|_\infty^2\bigr]\Bigr).
\end{aligned}
\end{equation}
\end{theorem}

\begin{proof}
Let the assumptions of the theorem hold. The solutions exist and are unique by Corollary \ref{C:main}. If the right-hand side of \eqref{e:5.2} is infinite, there is nothing to prove, so we assume that it is finite. Set
\begin{align*}
\Delta\xi&:=\xi^{(1)}-\xi^{(2)},\\
\rho&:=\phi^{(1)}(X^{(1)}_T,\PP_{X^{(1)}_T})-\phi^{(2)}(X^{(1)}_T,\PP_{X^{(1)}_T}),\\
\Delta\bar\phi&:=\phi^{(2)}(X^{(1)}_T,\PP_{X^{(1)}_T})-\phi^{(2)}(X^{(2)}_T,\PP_{X^{(2)}_T}),
\end{align*}
so that $\Delta Y_T=\rho+\Delta\bar\phi$ and $|\rho|\le\|\phi^{(1)}-\phi^{(2)}\|_\infty$. Let $\Delta b_t$, $\Delta g_t$, $\Delta\de_t$, $\Delta\si_t$ and $\Delta h_t$ denote the differences of the coefficients evaluated along $\Theta^{(1)}$ and $\Theta^{(2)}$, as in Lemma \ref{L:4.4}(ii). Set $\Delta\Theta:=(\Delta X,\Delta Y,\Delta Z)$, $\Xi:=\EE[|\Delta\xi|^2]+\EE[\|\phi^{(1)}-\phi^{(2)}\|_\infty^2]$, and let $\sC_X(\Delta\Theta)$ and $\sC_{YZ}(\Delta\Theta)$ be as in Lemma \ref{L:4.5}. The processes $\Delta X$ and $\Delta Y$ satisfy \eqref{e:4.16} with $\Delta X_0=\Delta\xi$, $\mathfrak y=\Delta Y_T$, $\mathfrak b=\Delta b$, $\mathfrak d=\Delta\de$, $\mathfrak s=\Delta\si$, $\mathfrak g=\Delta g$ and $\mathfrak h=\Delta h$. By Lemma \ref{L:4.4}(ii), \eqref{e:4.17} holds with $C_1=40K^2(\ka\vee\ka^{-1})$ and $f=0$. Let $C_2$ and $C_4$ be as in Lemma \ref{L:apriori} for this $C_1$.

(Integration by parts.) We apply the It\^o product formula to $\langle \Delta X_t,G^{\mathrm{tr}}\Delta Y_t\rangle$ on $[0,T]$ and take expectations. The stochastic integrals are martingales by Lemma \ref{L:4.5b}(i) and (iii). By Lemma \ref{L:4.5}, we obtain
\[
\EE\bigl[\langle G\Delta X_T,\Delta Y_T\rangle\bigr]-\EE\bigl[\langle G\Delta\xi,\Delta Y_0\rangle\bigr]\le-\beta_1\,\sC_X(\Delta\Theta)-\beta_2\,\sC_{YZ}(\Delta\Theta) .
\]
By \eqref{e:3.5} for $\phi^{(2)}$, $\EE\bigl[\langle\Delta\bar\phi,G\Delta X_T\rangle\bigr]\ge\al\,\EE[|G\Delta X_T|^2]\ge0$. Hence, for all $\epsilon,\vartheta>0$,
\begin{equation}\label{e:5.3}
\begin{aligned}
&\beta_1\,\sC_X(\Delta\Theta)+\beta_2\,\sC_{YZ}(\Delta\Theta)+\al\,\EE[|G\Delta X_T|^2]\\
&\qquad\le|G|\,\EE\bigl[|\Delta X_T|\,|\rho|\bigr]+|G|\,\EE\bigl[|\Delta\xi|\,|\Delta Y_0|\bigr]\\
&\qquad\le|G|\Bigl(\epsilon\,\EE[|\Delta X_T|^2]+\frac1{4\epsilon}\,\EE[|\rho|^2]+\frac1{4\vartheta}\,\EE[|\Delta\xi|^2]+\vartheta\,\EE[|\Delta Y_0|^2]\Bigr).
\end{aligned}
\end{equation}
Moreover, by \eqref{e:4.7}, $\EE[|\Delta Y_T|^2]\le2\,\EE[|\rho|^2]+8K^2\,\EE[|\Delta X_T|^2]$. By \eqref{e:4.19} with $t=0$,
\begin{equation}\label{e:5.4}
\EE[|\Delta Y_0|^2]\le C_4\Bigl(2\,\EE[|\rho|^2]+8K^2\,\EE[|\Delta X_T|^2]+\int_0^T\EE[|\Delta X_s|^2]ds\Bigr).
\end{equation}

{\em Case (a): Hypothesis \ref{H:3.1}(v)(a) holds.} Then $n\ge p$ and $\beta_2>0$. By \eqref{e:3.0b}, $\int_0^T\EE[|\Delta Y_s|^2]ds+\EE\bigl[\int_0^T|\Delta Z_s|^2\dLs\bigr]\le |G^+|^2\sC_{YZ}(\Delta\Theta)$. By \eqref{e:4.18},
\begin{equation}\label{e:5.5}
\EE\Bigl[\sup_{t\le T}|\Delta X_t|^2\Bigr]\le e^{C_2T}\bigl(4\,\EE[|\Delta\xi|^2]+C_2|G^+|^2\sC_{YZ}(\Delta\Theta)\bigr).
\end{equation}
Since $\EE[|\Delta X_T|^2]\le \EE[\sup_{t\le T}|\Delta X_t|^2]$ and $\int_0^T\EE[|\Delta X_s|^2]ds\le T\,\EE[\sup_{t\le T}|\Delta X_t|^2]$, \eqref{e:5.4} gives $\EE[|\Delta Y_0|^2]\le C_4\bigl(2\,\EE[|\rho|^2]+(8K^2+T)\,\EE[\sup_{t\le T}|\Delta X_t|^2]\bigr)$. We substitute these bounds into \eqref{e:5.3}, drop the nonnegative terms $\beta_1\sC_X(\Delta\Theta)$ and $\al\,\EE[|G\Delta X_T|^2]$ on its left-hand side, and choose $\epsilon$ and $\vartheta$ so small that the coefficient of $\sC_{YZ}(\Delta\Theta)$ on the right-hand side is at most $\beta_2/2$. Then $\sC_{YZ}(\Delta\Theta)\le C\,\Xi$, hence $\EE[\sup_{t\le T}|\Delta X_t|^2]\le C\,\Xi$ by \eqref{e:5.5}, and $\Lambda_{0,T}(\Delta\Theta)\le T\,\EE[\sup_{t\le T}|\Delta X_t|^2]+|G^+|^2\sC_{YZ}(\Delta\Theta)\le C\,\Xi$.

{\em Case (b): Hypothesis \ref{H:3.1}(v)(a) does not hold.} Then Hypothesis \ref{H:3.1}(v)(b) holds, so $n\le p$, $\beta_1>0$ and $\al>0$. By \eqref{e:3.0b}, $\EE[|\Delta X_T|^2]\le |G^+|^2\EE[|G\Delta X_T|^2]$ and $\int_0^T\EE[|\Delta X_s|^2]ds\le |G^+|^2\sC_X(\Delta\Theta)$. By \eqref{e:5.4}, $\EE[|\Delta Y_0|^2]\le C_4(2\,\EE[|\rho|^2]+8K^2|G^+|^2\EE[|G\Delta X_T|^2]+|G^+|^2\sC_X(\Delta\Theta))$. We substitute these bounds into \eqref{e:5.3}, drop the nonnegative term $\beta_2\sC_{YZ}(\Delta\Theta)$ on its left-hand side, and choose $\epsilon$ and $\vartheta$ so small that the terms with $\sC_X(\Delta\Theta)$ and $\EE[|G\Delta X_T|^2]$ on the right-hand side of \eqref{e:5.3} add up to at most $\frac12\beta_1\sC_X(\Delta\Theta)+\frac12\al\,\EE[|G\Delta X_T|^2]$. Then $\sC_X(\Delta\Theta)+\EE[|G\Delta X_T|^2]\le C\,\Xi$. Hence $\EE[|\Delta X_T|^2]+\int_0^T\EE[|\Delta X_s|^2]ds\le C\,\Xi$, and \eqref{e:4.19} gives $\Lambda_{0,T}(\Delta\Theta)\le C\,\Xi$.

(Supremum bounds.) In both cases $\Lambda_{0,T}(\Delta\Theta)\le C\,\Xi$, and $\EE[|\Delta Y_0|^2]\le C\,\Xi$ by \eqref{e:5.4}. By Lemma \ref{L:4.5b}(ii) applied to $\Delta X$ and to $\Delta Y_t=\Delta Y_0-\int_0^t\Delta g_s\,ds-\int_0^t\Delta h_s\dLs+\int_0^t\Delta Z_s\dBs$, and by \eqref{e:4.6}, \eqref{e:4.8},
\[
\EE\Bigl[\sup_{t\le T}|\Delta X_t|^2\Bigr]+\EE\Bigl[\sup_{t\le T}|\Delta Y_t|^2\Bigr]\le C\bigl(\EE[|\Delta\xi|^2]+\EE[|\Delta Y_0|^2]+\Lambda_{0,T}(\Delta\Theta)\bigr)\le C\,\Xi .
\]
Together with $\EE\bigl[\int_0^T|\Delta Z_t|^2\dL\bigr]\le\Lambda_{0,T}(\Delta\Theta)$, this gives \eqref{e:5.2}. All constants $C$ depend only on $T,\ka,K,|G|,|G^+|$ and $c_0$, because $\beta_2\ge c_0$ in Case (a), and $\beta_1\ge c_0$ and $\al\ge c_0$ in Case (b).
\end{proof}

\begin{remark}\label{R:5.2}
The constant $C$ in \eqref{e:5.2} depends on the constants $\beta_1$, $\beta_2$ and $\al$ of Hypothesis \ref{H:3.1} only through $\beta_2$ under Hypothesis \ref{H:3.1}(v)(a), and only through $\beta_1$ and $\al$ under Hypothesis \ref{H:3.1}(v)(b). The constant obtained in the proof grows exponentially in $T$. Under Hypothesis \ref{H:3.1}(v)(a), it suffices that \eqref{e:3.5} holds with $\al=0$. Under Hypothesis \ref{H:3.1}(v)(b), we need $\al>0$, as in \cite{BensoussanYamZhang2015}.
\end{remark}

\medskip

{\bf Statement on  AI use.}  The main ideas  and the approach of this paper were developed by the authors.  
After the manuscript is completely written,   the authors used AI tools (Claude)  to  check the mathematical arguments,  
assist with some proof revisions,  and   polish the presentation. Both authors have reviewed the final manuscript and take full responsibility for its content.


\bigskip

\begin{thebibliography}{99}

\bibitem{BensoussanYamZhang2015}
A. Bensoussan, S. C. P. Yam and Z. Zhang,
Well-posedness of mean-field type forward-backward stochastic differential equations,
\emph{Stochastic Process. Appl.} \textbf{125} (2015), no.~9, 3327--3354.

\bibitem{Bertoin1999}
J. Bertoin,
Subordinators: examples and applications,
in \emph{Lectures on Probability Theory and Statistics (Saint-Flour, 1997)}, Lecture Notes in Math. 1717, Springer, Berlin, 1999, 1--91.

\bibitem{BuckdahnEtAl2009}
R. Buckdahn, B. Djehiche, J. Li and S. Peng,
Mean-field backward stochastic differential equations: a limit approach,
\emph{Ann. Probab.} \textbf{37} (2009), no.~4, 1524--1565.

\bibitem{BuckdahnLiPeng2009}
R. Buckdahn, J. Li and S. Peng,
Mean-field backward stochastic differential equations and related partial differential equations,
\emph{Stochastic Process. Appl.} \textbf{119} (2009), no.~10, 3133--3154.

\bibitem{CamilliDeMaio2019}
F. Camilli and R. De Maio,
A time-fractional mean field game,
\emph{Adv. Differential Equations} \textbf{24} (2019), no.~9--10, 531--554.

\bibitem{CarmonaDelarue2013}
R. Carmona and F. Delarue,
Mean field forward-backward stochastic differential equations,
\emph{Electron. Commun. Probab.} \textbf{18} (2013), no.~68, 1--15.

\bibitem{ChenFengZhang2026}
Z.-Q. Chen, X. Feng and S. Zhang,
Linear quadratic mean-field game with sub-diffusions,
preprint, 2026.

\bibitem{CvitanicMa1996}
J. Cvitani\'c and J. Ma,
Hedging options for a large investor and forward-backward SDE's,
\emph{Ann. Appl. Probab.} \textbf{6} (1996), no.~2, 370--398.

\bibitem{DiNunnoHaferkorn2017}
G. Di Nunno and H. Haferkorn,
A maximum principle for mean-field SDEs with time change,
\emph{Appl. Math. Optim.} \textbf{76} (2017), no.~1, 137--176; arXiv:1608.05993.

\bibitem{HuPeng1995}
Y. Hu and S. Peng,
Solution of forward-backward stochastic differential equations,
\emph{Probab. Theory Related Fields} \textbf{103} (1995), no.~2, 273--283.

\bibitem{JinSong2024}
S. Jin and Q. Song,
Stochastic maximum principle for a time-changed mean field game,
\emph{Math. Control Relat. Fields} \textbf{14} (2024), no.~1, 191--198.

\bibitem{Kac1956}
M. Kac,
Foundations of kinetic theory,
in \emph{Proceedings of the Third Berkeley Symposium on Mathematical Statistics and Probability, 1954--1955, Vol. III}, University of California Press, Berkeley and Los Angeles, 1956, 171--197.

\bibitem{Kesten1969}
H. Kesten,
Hitting probabilities of single points for processes with stationary independent increments,
\emph{Mem. Amer. Math. Soc.} \textbf{93} (1969).

\bibitem{LasryLions2006}
J.-M. Lasry and P.-L. Lions,
Jeux \`a champ moyen. II. Horizon fini et contr\^ole optimal,
\emph{C. R. Math. Acad. Sci. Paris} \textbf{343} (2006), no.~10, 679--684.

\bibitem{LasryLions2007}
J.-M. Lasry and P.-L. Lions,
Mean field games,
\emph{Jpn. J. Math.} \textbf{2} (2007), no.~1, 229--260.

\bibitem{McKean1966}
H. P. McKean, Jr.,
A class of Markov processes associated with nonlinear parabolic equations,
\emph{Proc. Nat. Acad. Sci. U.S.A.} \textbf{56} (1966), no.~6, 1907--1911.

\bibitem{MeerschaertScheffler2004}
M. M. Meerschaert and H.-P. Scheffler,
Limit theorems for continuous-time random walks with infinite mean waiting times,
\emph{J. Appl. Probab.} \textbf{41} (2004), no.~3, 623--638.

\bibitem{MetzlerKlafter2000}
R. Metzler and J. Klafter,
The random walk's guide to anomalous diffusion: a fractional dynamics approach,
\emph{Phys. Rep.} \textbf{339} (2000), no.~1, 1--77.

\bibitem{PengWu1999}
S. Peng and Z. Wu,
Fully coupled forward-backward stochastic differential equations and applications to optimal control,
\emph{SIAM J. Control Optim.} \textbf{37} (1999), no.~3, 825--843.

\bibitem{RevuzYor1999}
D. Revuz and M. Yor,
\emph{Continuous Martingales and Brownian Motion}, third edition,
Grundlehren der mathematischen Wissenschaften \textbf{293}, Springer-Verlag, Berlin, 1999.

\bibitem{SinRiKim2022}
M.-G. Sin, K.-I. Ri and K.-H. Kim,
Existence and uniqueness of solution for coupled fractional mean-field forward-backward stochastic differential equations,
\emph{Statist. Probab. Lett.} \textbf{190} (2022), Paper No.~109608.

\bibitem{Yong1997}
J. Yong,
Finding adapted solutions of forward-backward stochastic differential equations: method of continuation,
\emph{Probab. Theory Related Fields} \textbf{107} (1997), no.~4, 537--572.

\bibitem{Yong2013}
J. Yong,
Linear-quadratic optimal control problems for mean-field stochastic differential equations,
\emph{SIAM J. Control Optim.} \textbf{51} (2013), no.~4, 2809--2838.

\bibitem{ZhangChenSMP2024}
S. Zhang and Z.-Q. Chen,
Stochastic maximum principle for subdiffusions and its applications,
\emph{SIAM J. Control Optim.} \textbf{62} (2024), no.~2, 953--981.

\bibitem{ZhangChenFBSDE2024}
S. Zhang and Z.-Q. Chen,
Fully coupled forward-backward stochastic differential equations driven by sub-diffusions,
\emph{J. Differential Equations} \textbf{405} (2024), 337--358.

\bibitem{ZhangChenCoupledSMP2024}
S. Zhang and Z.-Q. Chen,
Stochastic maximum principle for fully coupled forward-backward stochastic differential equations driven by subdiffusion,
\emph{SIAM J. Control Optim.} \textbf{62} (2024), no.~5, 2433--2455.

\bibitem{ZhangChenBS2026}
S. Zhang and Z.-Q. Chen,
Sub-diffusive Black--Scholes model and structure-preserving Girsanov transform,
preprint, 2026, arXiv:2511.10371v2 [math.PR].

\bibitem{ZhangChenMFControl2026}
S. Zhang and Z.-Q. Chen,
Mean-field stochastic differential equations driven by sub-diffusions and their control problem,
preprint, 2026, arXiv:2609.22883 [math.PR].

\bibitem{ZhangChenGeneralSMP2026}
S. Zhang and Z.-Q. Chen,
Stochastic maximum principle for multi-dimensional sub-diffusions with general subordinators,
preprint, arXiv:2612.45299 [math.PR].

\bibitem{ZhangChenMRT2026}
S. Zhang and Z.-Q. Chen,
Martingale representation theorem for sub-diffusions,
preprint, 2026.

\end{thebibliography}
\end{document}